\documentclass[11pt,a4paper]{article}
\usepackage{amsmath,amsthm,amssymb,microtype}

\usepackage[a4paper,textwidth=159mm,textheight=241mm,centering]{geometry}
\usepackage[hidelinks,bookmarksnumbered]{hyperref}
\hypersetup{pdfauthor={Yang Huang},pdftitle={The Turan number of the 4-uniform simplex and maximum simplicial cocycles}}
\newtheorem{theorem}{Theorem}[section]
\newtheorem{lemma}[theorem]{Lemma}
\newtheorem{proposition}[theorem]{Proposition}
\newtheorem{corollary}[theorem]{Corollary}
\theoremstyle{remark}

\DeclareMathOperator{\ex}{ex}
\DeclareMathOperator{\op}{op}
\newcommand{\E}{\mathbb E}
\newcommand{\F}{\mathbb F_2}
\newcommand{\K}{K_5^{(4)}}
\newcommand{\cX}{\mathcal X}
\newcommand{\cY}{\mathcal Y}
\newcommand{\cP}{\mathcal P}
\newcommand{\cN}{\mathcal N}
\newcommand{\cQ}{\mathcal Q}
\newcommand{\cM}{\mathcal M}
\newcommand{\cR}{\mathcal R}
\newcommand{\cU}{\mathcal U}
\newcommand{\cV}{\mathcal V}
\newcommand{\cE}{\mathcal E}
\newcommand{\ind}{\mathbf 1}
\newcommand{\sym}{\mathbin{\triangle}}
\newcommand{\norm}[1]{\lVert #1\rVert}
\newcommand{\floor}[1]{\lfloor #1\rfloor}
\newcommand{\ceil}[1]{\lceil #1\rceil}
\allowdisplaybreaks[1]
\newcommand{\eps}{\varepsilon}
\makeatletter
\renewcommand{\@fnsymbol}[1]{\ensuremath{\ast}}
\makeatother
\title{The Tur\'an number of the $4$-uniform simplex\\ and maximum simplicial cocycles}
\author{Yang Huang\thanks{Moscow Institute of Physics and Technology, Dolgoprudny, Russia.
\texttt{1060393815@qq.com}.}}
\date{}
\begin{document}
\maketitle
\setlength{\abovedisplayskip}{9pt plus 2pt minus 4pt}
\setlength{\belowdisplayskip}{\abovedisplayskip}
\begin{abstract}
A $4$-graph is a cocycle if every $5$-set spans an even number
of edges. Kalai conjectured that the maximum size of a cocycle on
$n$ vertices equals the Tur\'an number of $\K$. We prove that there
exists an integer $n_0$ such that, for every $n\ge n_0$, Kalai's
equality holds and every extremal $\K$-free $4$-graph is a cocycle.
We classify these extremal graphs and show that each differs from
a Giraud graph at most in the link of one $2$-set. We disprove
Markstr\"om's conjecture by showing that for infinitely many $n$
there exist extremal $\K$-free $4$-graphs that are not Giraud
graphs. We also show that the maximum edge density in both problems
is $11/16+3/(4n)+o(1/n)$, answering a question of Mackey.
\end{abstract}

\section{Introduction}
Let $[n]=\{1,\ldots,n\}$. For distinct vertices $i_1,\ldots,i_r$,
we write $i_1\cdots i_r$ for $\{i_1,\ldots,i_r\}$. We identify a
$k$-uniform hypergraph, or \emph{$k$-graph}, on $[n]$ with its edge
set $H\subseteq\binom{[n]}k$ and write $e(H)=|H|$. For $n\ge k$,
its edge density is $e(H)/\binom nk$. Two $k$-graphs $F$ and $G$
on $[n]$ \emph{agree on} a family $\mathcal A\subseteq\binom{[n]}k$
if $F\cap\mathcal A=G\cap\mathcal A$. For sets $X$ and $Y$, we write
$X\sym Y=(X\setminus Y)\cup(Y\setminus X)$ for their symmetric difference.

A $k$-graph is a \emph{simplicial $(k-1)$-cocycle}, or simply a
\emph{cocycle}, if every $(k+1)$-set spans an even number of edges.
Let $f(n,k)$ be the maximum number of edges in a cocycle on $[n]$
and let $\ex(n,K_{k+1}^{(k)})$ be the maximum number of edges in a
$k$-graph on $[n]$ containing no copy of $K_{k+1}^{(k)}$.
If $k$ is even, every cocycle is $K_{k+1}^{(k)}$-free, since
$K_{k+1}^{(k)}$ has $k+1$ edges.
Kalai~\cite{Ka,Ka15} conjectured that $f(n,k)=\ex(n,K_{k+1}^{(k)})$
for every even integer $k\ge2$ and every $n$.

In this paper, we study the $4$-uniform case of Kalai's conjecture.
The constructions of de Caen, Kreher and Wiseman~\cite{dCKW} and
Giraud~\cite{Gi} give cocycles with edge density tending to $11/16$.
Markstr\"om~\cite{Mk} determined $\ex(n,\K)$ for $n\le16$ and
observed that Giraud's construction attains this bound for every such $n$.
Mackey~\cite{Ma} proved that the maximum edge density of a cocycle
tends to $11/16$. Wang~\cite{Wa} proved the same limit for
$\K$-free $4$-graphs, settling a conjecture of Sidorenko~\cite{Si95}.
Both Mackey and Wang also proved stability results.

We recall Giraud's construction~\cite{Gi,Si,Wa}.
Let $V=[n]$ and write $V$ as a disjoint union $A\sqcup B$.
Let $M=(M_{xu})\in\{-1,1\}^{A\times B}$ be a matrix with entries
in $\{-1,1\}$ whose rows and columns are indexed by $A$ and $B$,
respectively. We call a $4$-set $E\subseteq V$ \emph{pure},
\emph{ordinary} or a \emph{rectangle} according as
$\min\{|E\cap A|,|E\cap B|\}$ is $0$, $1$ or $2$.
The \emph{Giraud graph} $G(A,B,M)$ consists of all ordinary $4$-sets
and those rectangles $xyuv$ with $x,y\in A$ and $u,v\in B$ for which
$M_{xu}M_{xv}M_{yu}M_{yv}=-1$.

Every Giraud graph is a cocycle. To see this, let $X\in\binom V5$.
By symmetry, we may assume that $|X\cap A|\ge |X\cap B|$.
If $|X\cap B|=0$, then all $4$-subsets of $X$ are pure, so $X$
spans no edges. If $|X\cap B|=1$, then $X$ contains four ordinary
$4$-sets and one pure $4$-set, so it spans exactly four edges.
Finally, suppose that $|X\cap B|=2$ and write $X=xyzuv$, where
$x,y,z\in A$ and $u,v\in B$. Then $X$ contains two ordinary $4$-sets
and three rectangles $xyuv$, $xzuv$ and $yzuv$.
The product of the three quantities $M_{au}M_{av}M_{bu}M_{bv}$
over $ab\in\{xy,xz,yz\}$ is $1$, since each of the six matrix
entries occurs exactly twice and has square $1$. Hence either zero
or two of the three rectangles are edges. Thus $X$ spans an even
number of edges in all cases.

Let $g(n)$ be the maximum of $e(G(A,B,M))$ over all partitions
$[n]=A\sqcup B$ and all matrices $M\in\{-1,1\}^{A\times B}$.

To describe the other extremal graphs, we need the following
definitions. Let $H$ be a $4$-graph on $[n]$. For a $2$-set
$xy\subseteq[n]$, the \emph{link} of $xy$ in $H$ is the graph
on $[n]\setminus\{x,y\}$ defined by
\[
 L_H(xy)=\left\{ij\in\binom{[n]\setminus\{x,y\}}2:xyij\in H\right\}.
\]
Let $X$ be a finite set and let $X=Y\sqcup Z$. The \emph{cut}
determined by $Y$ and $Z$ is the graph on $X$ with edge set
$C(Y,Z)=\{\{y,z\}:y\in Y,\ z\in Z\}$.
We call $C(Y,Z)$ \emph{balanced} if $\bigl||Y|-|Z|\bigr|\le1$.

A \emph{Hadamard matrix} of order $s$ is an $s\times s$ matrix
with entries in $\{-1,1\}$ whose rows are mutually orthogonal.
We call $s$ a \emph{Hadamard order} if such a matrix exists.
Suppose that $n=2s+1$, where $s$ is a Hadamard order. Let
$[n]=A\sqcup B$ with $|A|=s+1$ and $|B|=s$. Let
$M\in\{-1,1\}^{A\times B}$ be obtained by duplicating a row of a
Hadamard matrix of order $s$, and let $x,y\in A$ index the original
row and its copy, respectively. Put $G=G(A,B,M)$. Since $M_{xu}=M_{yu}$
for every $u\in B$, no rectangle containing $xy$ belongs to $G$.
Hence $L_G(xy)=C(A\setminus\{x,y\},B)$.

For any partition $[n]\setminus\{x,y\}=Y\sqcup Z$ with $|Y|=s-1$
and $|Z|=s$, define
\[
 H=\bigl(G\setminus\{xyij:ij\in L_G(xy)\}\bigr)
       \cup\{xyij:ij\in C(Y,Z)\}.
\]
Thus $L_H(xy)=C(Y,Z)$, and $H$ and $G$ agree on all $4$-sets
not containing $xy$. Let $\mathcal L_n$ be the family of all
$4$-graphs $H$ obtained in this way. In all other cases, let
$\mathcal L_n=\varnothing$.

Our main result is the following.

\begin{theorem}\label{kalai}
There exists a positive integer $n_0$ such that for every $n\ge n_0$,
\[
             \ex(n,\K)=f(n,4)=g(n).
\]
Every maximum $\K$-free $4$-graph on $n$ vertices is a cocycle.
The extremal graphs are precisely the Giraud graphs of size $g(n)$
and the members of $\mathcal L_n$.
\end{theorem}

Throughout the paper, we choose $n_0\ge17$ large enough for all
results stated for $n\ge n_0$ to hold simultaneously.
For every maximum $\K$-free $4$-graph $H$, Wang's stability
theorem~\cite{Wa} gives a Giraud graph $G$ with
$|H\sym G|=O(n^{7/2})$ (see \eqref{stability}).
For every $n\ge n_0$, Theorem~\ref{kalai} allows us to choose $G$
of size $g(n)$ so that $H$ and $G$ differ at most in the link of
one $2$-set. Thus $|H\sym G|\le\binom{n-2}2$.

It remains open whether $f(n,4)=\ex(n,\K)$ holds for every $n$.

We next consider the first correction term in the maximum edge density.
Color the triples of $[n]$ red or blue. A $4$-set is called \emph{even}
or \emph{odd} according as it contains an even or odd number of red
triples. The odd $4$-sets form a cocycle, since each red triple in
a $5$-set belongs to exactly two of its $4$-subsets.
Conversely, given a cocycle $H$, fix $v\in[n]$ and color all triples
containing $v$ blue. For each triple $ijk\subseteq[n]\setminus\{v\}$,
color $ijk$ red precisely when $vijk\in H$. The only triple in $vijk$
that can be red is $ijk$, so $vijk$ is odd if and only if $vijk\in H$.
For a $4$-set $ijkl$ not containing $v$, the number of red triples in
$ijkl$ equals the number of edges of $H$ in $vijkl$ containing $v$.
Since $vijkl$ spans an even number of edges, this number is odd
if and only if $ijkl\in H$.

For $n\ge4$, define $m_n$ so that $m_n\binom n4$ is the minimum
number of even $4$-sets over all red--blue colorings of
$\binom{[n]}3$. Let $T(n,5,4)$ be the minimum size of a family
$\mathcal F\subseteq\binom{[n]}4$ such that every $5$-subset of
$[n]$ contains at least one member of $\mathcal F$. Then
\begin{equation}\label{translation}
 T(n,5,4)=\binom n4-\ex(n,\K)\le \binom n4-f(n,4)=m_n\binom n4.
\end{equation}
Mackey~\cite{Ma} proved that
\[
 \frac34\le \liminf_{n\to\infty} n\left(\frac5{16}-m_n\right)
 \le \limsup_{n\to\infty} n\left(\frac5{16}-m_n\right)
 \le 0.752427.
\]
He asked whether $m_n=5/16-3/(4n)+o(n^{-1})$.
Wang~\cite{Wa} proved that
\[
 \frac34\le\liminf_{n\to\infty}\delta_n
 \le\limsup_{n\to\infty}\delta_n\le\frac98,
 \qquad
 \delta_n=n\left(\frac5{16}-\frac{T(n,5,4)}{\binom n4}\right).
\]
The following theorem answers Mackey's question affirmatively and
establishes the same first correction term for $T(n,5,4)/\binom n4$.

\begin{theorem}\label{main}
As $n\to\infty$,
\begin{equation}\label{expansion}
 f(n,4)=\ex(n,\K)=\frac{11}{16}\binom n4+\frac{n^3}{32}+o(n^3).
\end{equation}
In particular,
\[
 m_n=\frac{T(n,5,4)}{\binom n4}=\frac5{16}-\frac3{4n}+o(n^{-1}).
\]
\end{theorem}

For nonnegative integers $a$ and $b$ with $a+b=n$, define
\[
 U(a,b)=b\binom a3+a\binom b3+
 \frac18\left(b^2\binom a2+a^2\binom b2\right),\qquad
 U_0(n)=U(\ceil{n/2},\floor{n/2}).
\]
For positive integers $t$ and $r$, define
\[
 \Lambda(t,r)=
 \begin{cases}
 0 & r\equiv0\pmod4,\\
 \binom t2 & r\text{ odd},\\
 4\left(\binom{\floor{t/2}}2+\binom{\ceil{t/2}}2\right)
                                      & r\equiv2\pmod4.
 \end{cases}
\]
Let $v_1,\ldots,v_t\in\{-1,1\}^r$. Then
\[
 \sum_{1\le i<j\le t}\langle v_i,v_j\rangle^2\ge\Lambda(t,r).
\]
This is immediate if $4\mid r$. If $r$ is odd, then every inner
product is odd and hence has absolute value at least one.
For $r\equiv2\pmod4$, let $A_i$ be the set of coordinates in which
$v_i$ is negative. Partition $[t]$ into two classes according to
the parity of $|A_i|$. If $i$ and $j$ belong to the same class,
then $|A_i\sym A_j|=|A_i|+|A_j|-2|A_i\cap A_j|$ is even.
Consequently, $\langle v_i,v_j\rangle=r-2|A_i\sym A_j|\equiv2\pmod4$,
so $\langle v_i,v_j\rangle^2\ge4$.

Let $p\ge q$ be the sizes of the two classes. Then
\[
 \sum_{1\le i<j\le t}\langle v_i,v_j\rangle^2
 \ge 4\left(\binom p2+\binom q2\right).
\]
If $p\ge q+2$, replacing $(p,q)$ by $(p-1,q+1)$ decreases the
right-hand side by $4(p-q-1)>0$. Thus the right-hand side is
minimized when $p=\ceil{t/2}$ and $q=\floor{t/2}$, giving the
desired bound.

Set $a_0=\ceil{n/2}$, $b_0=\floor{n/2}$ and define
\begin{equation}\label{target}
 \Delta_n=\frac{a_0b_0(a_0-b_0)}{16}
             +\frac{\Lambda(b_0,a_0)}4,\qquad B_n=U_0(n)-\Delta_n.
\end{equation}
Let $\mathcal G_n$ consist of all Giraud graphs $G(A,B,M)$
satisfying $|A|=a_0$, $|B|=b_0$ and
\[
 \sum_{\{u,v\}\in\binom{B}{2}}
    \left(\sum_{x\in A}M_{xu}M_{xv}\right)^2=\Lambda(b_0,a_0).
\]
For $u\in B$, let $M_u$ denote the column of $M$ indexed by $u$.
The preceding equality holds if and only if the corresponding
condition below is satisfied.
\begin{itemize}
\item If $a_0\equiv0\pmod4$, then $\langle M_u,M_v\rangle=0$
for all distinct $u,v\in B$.
\item If $a_0$ is odd, then $|\langle M_u,M_v\rangle|=1$
for all distinct $u,v\in B$.
\item If $a_0\equiv2\pmod4$, let
\[
 B_i=\{u\in B:|\{x\in A:M_{xu}=-1\}|\equiv i\pmod2\},
 \qquad i=0,1.
\]
Then $\bigl||B_0|-|B_1|\bigr|\le1$ and, for all distinct $u,v\in B$,
\[
 |\langle M_u,M_v\rangle|=
 \begin{cases}
 2 & \text{if }u,v\in B_i\text{ for some }i\in\{0,1\},\\
 0 & \text{otherwise}.
 \end{cases}
\]
\end{itemize}

\begin{theorem}\label{sharp}
For every $n\ge n_0$ and every $\K$-free $4$-graph $H$ on $[n]$,
we have $e(H)\le B_n$. Equality holds if and only if
$H\in\mathcal G_n\cup\mathcal L_n$.
\end{theorem}

Sidorenko~\cite{Si95} used Hadamard matrices to construct Giraud
graphs with $B_n$ edges for seven consecutive values of $n$.
Theorem~\ref{sharp} establishes their optimality for $n\ge n_0$.

\begin{theorem}\label{consecutive}
Let $m$ be a Hadamard order and let $n\ge n_0$ satisfy
$2m-5\le n\le2m+1$. Then
\[
 f(n,4)=\ex(n,\K)=g(n)=B_n.
\]
The extremal graphs are precisely the members of
$\mathcal G_n\cup\mathcal L_n$.
\end{theorem}

Markstr\"om~\cite{Mk} conjectured that for every $n\ge12$,
every $\K$-free $4$-graph on $n$ vertices with $\ex(n,\K)$ edges
is a Giraud graph. The following theorem disproves this conjecture.

\begin{theorem}\label{counter}
For every Hadamard order $m\ge8$, there exists a maximum $\K$-free
$4$-graph on $2m+1$ vertices which is not a Giraud graph.
The same holds for maximum cocycles.
\end{theorem}

Taking $m=8$, we obtain a counterexample to Markstr\"om's conjecture
already for $n=17$. Theorems~\ref{kalai} and~\ref{counter}
together imply that for every $n\ge n_0$, there exists a maximum
$\K$-free $4$-graph on $n$ vertices which is not a Giraud graph
if and only if $n=2s+1$ for some Hadamard order $s$.
The same holds for maximum cocycles.

\subsection{Outline of the proof}\label{outline}
We compare a maximum $\K$-free $4$-graph $H$ on $[n]$ with a
Giraud graph $G=G(A,B,M)$ minimizing $|H\sym G|$ over all Giraud
graphs on $[n]$. Our aim is to show that $e(H)\le e(G)$ and to
determine when equality holds.

For every $Q\in H\cap\binom A4$ and every $u\in B$, at least one
ordinary $4$-set in $\binom{Q\cup\{u\}}4$ is missing from $H$,
since $H$ is $\K$-free. We call a missing ordinary $4$-set a
\emph{hole}. We distribute one unit of weight equally among the
holes in $Q\cup\{u\}$ and proceed analogously with the parts
interchanged. The degree--weight function in Section~\ref{weights}
bounds the weight received by each hole in terms of the degrees
of its triples. We use the remaining weight to bound the number
of rectangles in $H\setminus G$.

Many members of $H\sym G$ may contain the same $2$-set $xy$.
For $x,y\in A$, the $2$-sets $uv\in\binom B2$ with
$xyuv\in H\setminus G$ form a graph on $B$. To bound its size,
we exclude a small set of vertices $z\in A\setminus\{x,y\}$ and
maximize $|\{u\in B:xyzu\in H\}|$ over the remaining $z$.
For a bound in the other direction, we consider the graph on
$A\setminus\{x,y\}$ with edges $zz'$ such that $xyzz'\in H$.
We merge weights on nonadjacent vertices until the vertices of
positive weight form a clique. Assigning each $u\in B$ to at most
one vertex of this clique controls overlaps and determines the
structure of the link when the bounds are nearly tight.

These bounds already give the upper estimate in
Proposition~\ref{upper} and hence the first correction term in
Theorem~\ref{main}. To prove Theorem~\ref{kalai}, we also use a bound
on gaps between Hadamard orders. This reduces the error in the
comparison to $o(n^2)$ and allows us to show that the exceptional
$2$-sets form a matching. We divide the unused weight
of each hole among these $2$-sets, vary one row and one column of $M$
simultaneously, and count separately the $4$-sets containing two
members of the matching. This yields the exact equality and the
classification in Theorem~\ref{kalai}.

For the asymptotic formula for cocycles in Theorem~\ref{main},
the only external extremal results we need are those of
Mackey~\cite{Ma}. For general $\K$-free $4$-graphs, we use
Wang's finite inequality and stability theorem~\cite{Wa}, the
latter relying on Mackey's stability theorem~\cite{Ma}.

\section{Preliminaries}\label{matrices}

\subsection{Notation and matrix identities}\label{notation}

Let $G=G(A,B,M)$. Since interchanging $A$ and $B$ and transposing
$M$ leaves $G$ unchanged, we may assume that $a=|A|\ge b=|B|$.
Put $n=a+b$, $\ell=n/2$, $d=a-b$ and $d_0=n\bmod 2$.
Changing the sign of a row or a column also preserves $G$, since
each rectangle product uses either zero or two entries of that
row or column.

We call a $2$-set \emph{internal} if it is contained in $A$ or $B$,
and \emph{crossing} if it meets both parts. When referring to
$2$-sets, we identify $Y\times Z$ with the cut $C(Y,Z)$ for
disjoint sets $Y,Z$. A triple is \emph{pure} if it lies in one
part and \emph{mixed} otherwise. We use strings of letters to
specify how many vertices lie in each part. For instance, a
$4$-set of type $AAAB$ has three vertices in $A$ and one in $B$.
For a set $I$ and a vertex $u\notin I$, we write $Iu=I\cup\{u\}$.

For a hypergraph $H$ on $V$, let $H(E)$ be $1$ if $E\in H$ and
$0$ otherwise. For $I\subseteq V$, put
$\deg_H(I)=|\{E\in H:I\subseteq E\}|$.
We write $\deg_H(v)$ for $\deg_H(\{v\})$ and $H[U]$ for the
hypergraph induced by $U\subseteq V$. For a family $\mathcal W$
of $4$-sets and a triple $I$, we also write
$h_I(\mathcal W)=\deg_{\mathcal W}(I)$.

Given a $4$-graph $H$ on $[n]$, we call $G$ a \emph{nearest
Giraud graph} to $H$ if it minimizes $|H\sym G|$ over all
Giraud graphs on $[n]$. To \emph{toggle} the $4$-sets through a
triple $I$ means to replace $H$ by
$H\sym\{E\in\binom{[n]}4:I\subseteq E\}$.
This operation preserves the cocycle property, since it changes
either zero or two $4$-sets in every $5$-set.

For $R\ge0$, we write $D=o(R)$ if $|D|\le\epsilon_n R$ for some
$\epsilon_n\ge0$ with $\epsilon_n\to0$. In particular, $D=0$ when $R=0$.
We write $R\le\ell^{\beta+o(1)}$ if
$R=O_\eta(\ell^{\beta+\eta})$ for every fixed $\eta>0$.
We take a maximum over an empty family of nonnegative numbers
to be zero.

\paragraph{Counting rectangles.}
For $p\in\binom A2\cup\binom B2$, define
\[
 c_p=
 \begin{cases}
 \displaystyle\sum_{u\in B}M_{xu}M_{yu},
     &\text{if }p=xy\in\binom A2,\\[5pt]
 \displaystyle\sum_{x\in A}M_{xu}M_{xv},
     &\text{if }p=uv\in\binom B2.
 \end{cases}
\]
Put
\[
 S_A=\sum_{p\in\binom A2}c_p^2,\qquad
 S_B=\sum_{p\in\binom B2}c_p^2,\qquad S=S_A+S_B.
\]

Fix $xy\in\binom A2$. Let $B_+=\{u\in B:M_{xu}M_{yu}=1\}$
and $B_-=B\setminus B_+$. Since $|B_+|+|B_-|=b$ and
$|B_+|-|B_-|=c_{xy}$, we have $|B_\pm|=(b\pm c_{xy})/2$.
A rectangle $xyuv$ belongs to $G$ precisely when one of $u,v$
lies in $B_+$ and the other in $B_-$. Thus the number of
rectangles in $G$ containing $xy$ is
$|B_+||B_-|=(b^2-c_{xy}^2)/4$. Similarly, the number containing
a fixed $uv\in\binom B2$ is $(a^2-c_{uv}^2)/4$.

Let $r(G)$ count the rectangles in $G$ with respect to $A,B$.
Each rectangle contains exactly one $2$-set in each part, so
\[
 4r(G)=b^2\binom a2-S_A=a^2\binom b2-S_B.
\]
Averaging the two expressions for $r(G)$ and adding the
$b\binom a3+a\binom b3$ ordinary edges gives the first identity
below. Equating the two expressions gives the second.
\begin{equation}\label{gram}
 e(G)=U(a,b)-S/8,\qquad S_A-S_B=ab(a-b)/2.
\end{equation}
In particular, $e(G)=U(a,b)-ab(a-b)/16-S_B/4$.

We write $\norm M_{\op}$ and $\norm M_F$ for the operator norm
with respect to the Euclidean norm and the Frobenius norm,
respectively. The diagonal entries of $MM^{\mathsf T}$ are $b$,
and its off-diagonal entries are $c_{xy}$. Thus
$\norm{MM^{\mathsf T}-bI}_F^2=2S_A$. Hence
\[
 \norm M_{\op}^2=\norm{MM^{\mathsf T}}_{\op}
 \le b+\norm{MM^{\mathsf T}-bI}_F=b+\sqrt{2S_A}.
\]
Transposing $M$ gives $\norm M_{\op}^2\le a+\sqrt{2S_B}$.

\paragraph{Replacing a row.}
Let $V$ be the matrix obtained by deleting row $x$ of $M$. If we
insert a row $w^{\mathsf T}$ in its place, where $w\in\{-1,1\}^b$,
the contribution of the $2$-sets containing $x$ to $S_A$ becomes
$\|Vw\|^2$. For a uniformly random $w$ this has mean $(a-1)b$.

We shall also use a bound depending on the choice of a unit vector
$v\in\mathbb R^b$. Give each $w$ probability $2^{-b}(v^{\mathsf T}w)^2$.
These probabilities sum to one since the uniform mean of
$(v^{\mathsf T}w)^2$ is $\|v\|^2=1$. Under this distribution
$\E w_iw_j=2v_iv_j$ for $i\ne j$, as only the two cross terms
involving $i,j$ survive in the expansion. Since every diagonal entry
of $V^{\mathsf T}V$ is $a-1$, we obtain
\begin{equation}\label{signvariance}
 \min_{w\in\{-1,1\}^b}\|Vw\|^2
 \le \E\|Vw\|^2=(a-1)(b-2)+2\|Vv\|^2.
\end{equation}

\paragraph{The effect of the part sizes.}
Write $w=ab$ for the number of crossing $2$-sets.
Substituting $a+b=n$ and $a^2+b^2=n^2-2w$ in the definition of
$U(a,b)$ gives
\begin{equation}\label{poly}
 U(a,b)=w\left(\frac{n^2}6-\frac{9n}{16}+\frac23\right)
                -\frac5{24}w^2.
\end{equation}
Using $w=(n^2-d^2)/4$ and $a_0b_0=(n^2-d_0^2)/4$, we obtain
\begin{equation}\label{balance}
 U_0(n)-U(a,b)=\frac{d^2-d_0^2}{384}
       \left(6n^2-54n+64+5d^2+5d_0^2\right).
\end{equation}
Since $d=n-2b\ge0$, we have $d\ge d_0$. For $n\ge8$,
$6n^2-54n+64>0$, so the right-hand side of \eqref{balance}
is nonnegative and increases with $d$. In particular, $U(a,b)$ is largest when $a=a_0$
and $b=b_0$. Substituting $w=a_0b_0$ in \eqref{poly} also gives
\begin{equation}\label{Uexp}
 U_0(n)=\frac{11}{16}\binom n4+\frac{n^3}{32}+O(n^2).
\end{equation}

\subsection{Bounds on \texorpdfstring{$g(n)$}{g(n)}}\label{gbounds}

If $N$ is a Hadamard matrix of order $m$, then
$NN^{\mathsf T}=mI$ and hence $N^{\mathsf T}N=mI$.
In particular, its columns are mutually orthogonal as well.
For $m\ge3$ we have $4\mid m$. Indeed, by changing column signs
we may make the first row all ones. The second and third rows
then each have $m/2$ positive entries and differ in $m/2$
positions, so they are both positive in exactly $m/4$ positions.

\begin{lemma}\label{lower}
Let $n\ge8$ and let $m\ge a_0$ be a Hadamard order. Then
\[
 0\le U_0(n)-g(n)\le
 \frac{a_0b_0}{16(m-1)}
 \big((a_0-1)(m-b_0)+(b_0-1)(m-a_0)\big).
\]
In particular, $g(n)=U_0(n)-o(n^3)$ as $n\to\infty$.
\end{lemma}

\begin{proof}
The first inequality follows from \eqref{gram} and \eqref{balance}.
Choose $a_0$ rows and $b_0$ columns of a Hadamard matrix of order
$m$ independently and uniformly. Use the resulting submatrix $M$
to form $G=G(A,B,M)$ with $|A|=a_0$ and $|B|=b_0$.
Consider two of the chosen rows. The products
$\xi_1,\ldots,\xi_m$ of their corresponding entries before the
restriction to $b_0$ columns satisfy $\sum_i\xi_i=0$.
For indices $i,j$ chosen uniformly without replacement,
$\E(\xi_i\xi_j)=-1/(m-1)$, since
$\sum_{i\ne j}\xi_i\xi_j=(\sum_i\xi_i)^2-m=-m$.
Writing $J$ for the set of chosen columns, we obtain
\[
 \E\left(\sum_{i\in J}\xi_i\right)^2
 =b_0-\frac{b_0(b_0-1)}{m-1}=\frac{b_0(m-b_0)}{m-1}.
\]
For two columns the corresponding expectation is
$a_0(m-a_0)/(m-1)$. Summing over the $\binom{a_0}2$ choices of
rows and the $\binom{b_0}2$ choices of columns gives $\E S$.
By \eqref{gram}, $g(n)\ge\E\,e(G)=U_0(n)-\E S/8$, which gives
the upper bound on $U_0(n)-g(n)$.

It remains to find a Hadamard order $m\ge n/2$ with $m\sim n/2$.
As in Mackey~\cite{Ma}, take tensor products of Hadamard matrices
of orders $2$ and $12$~\cite{Pa}. Thus $2^i12^j$ is a Hadamard
order for all nonnegative integers $i,j$. Put $\theta=\log_2 12$, which is
irrational. Fix $0<\delta<1$. By the pigeonhole principle there
are integers $q>0$ and $h$ with $0<\eta=|q\theta-h|<\delta$.
Modulo one, the numbers $kq\theta$ for $0\le k\le\floor{1/\eta}$
are the multiples $k\eta$ or their negatives. The gaps between
consecutive points on the unit circle are therefore at most $\eta$.

Put $t=\log_2(n/2)$. Once $t\ge q\theta\floor{1/\eta}$, choose
$j=kq$ so that the fractional part of $j\theta$ is the first
of these points at or after the fractional part of $t$ in cyclic
order. Then $i=\ceil{t-j\theta}\ge0$ and $t\le i+j\theta\le t+\delta$.
Hence the least Hadamard order $m\ge n/2$ satisfies
$1\le 2m/n\le2^\delta$ for every such $n$. This proves $m\sim n/2$,
and the preceding bound now gives $U_0(n)-g(n)=o(n^3)$.
\end{proof}

For the exact result in Theorem~\ref{kalai} we need a stronger
estimate. If $n/2\le m\le n/2+D$ for a Hadamard order $m$,
Lemma~\ref{lower} gives $U_0(n)-g(n)=O(n^2(1+D))$.
By Kolpakov~\cite{Ko}, we may take $D=2^{C3^{\log^*n}}=n^{o(1)}$
for some absolute constant $C$, where $\log^*n$ is the number of
iterations of $\log_2$ needed to obtain a value at most two.
The estimate $D=n^{o(1)}$ also follows from Mark~\cite{Mar}. Thus
\begin{equation}\label{smallinput}
 0\le U_0(n)-g(n)\le\ell^{2+o(1)} .
\end{equation}

\begin{lemma}\label{duplication}
Let $m\ge8$ be a Hadamard order and put $n=2m+1$. Then
\begin{equation}\label{gstar}
 g(n)=B_n=U_0(n)-\frac{3m^2-m}{16}.
\end{equation}
Every member of $\mathcal L_n$ is a cocycle with $g(n)$ edges.
\end{lemma}

\begin{proof}
Here $a_0=m+1$ and $b_0=m$. Since $m+1$ is odd,
$\Lambda(m,m+1)=\binom m2$, giving the formula for $B_n$
in \eqref{gstar} by \eqref{target}.

First suppose that $a=m+1$ and $b=m$. The inner product of any
two columns of $M$ is odd, so $S_B\ge\binom m2$. By \eqref{gram},
\[
 e(G)=U_0(n)-\frac{m(m+1)}{16}-\frac{S_B}4\le B_n.
\]
Duplicating a row of a Hadamard matrix of order $m$ changes each
inner product of two distinct columns from zero to $1$ or $-1$.
Thus the resulting graph has $B_n$ edges. If $a\ge m+2$, then
\eqref{gram} and \eqref{balance} give
\[
 e(G)\le U(a,b)\le U(m+2,m-1)
       =B_n-\frac{(m-1)(5m-22)}{16}<B_n.
\]
This proves \eqref{gstar}.

Now let $G$ be the graph obtained by duplicating a row, and let
$x,y$ index its two copies. The link $L_G(xy)$ and its replacement in the definition of
$\mathcal L_n$ are both cuts with parts of sizes $m-1$ and $m$,
so the number of edges is unchanged. A $5$-set not containing
$xy$ is unaffected. In a $5$-set containing $xy$, the edges
through $xy$ correspond to the edges of the cut on the other
three vertices. Any cut induces either zero or two edges on
three vertices. Thus replacing the link preserves the parity
of the number of edges in every $5$-set. Since $G$ is a cocycle,
so is every member of $\mathcal L_n$.
\end{proof}

\subsection{The degree--weight method}\label{weights}

Let $H$ be a $4$-graph on $A\sqcup B$, where $a\ge b>0$.
Let $\cU$ be a family of holes, that is, ordinary $4$-sets missing
from $H$, and let $\cV$ be a family of pure edges of $H$. Write $\cU_A$
for the members of $\cU$ of type $AAAB$ and $\cV_A=\cV\cap\binom A4$.
Define $\cU_B,\cV_B$ similarly.

We use the degree--weight method of~\cite{Hu}. For each $q\in\cV_A$
and $u\in B$, distribute one unit of weight equally among the members
of $\cU_A$ in $q\cup\{u\}$. Let $W_A$ count the choices of
$(q,u)\in\cV_A\times B$ for which there is no such member.
For $D\in\cU_A$ let $\rho(D)$ denote the weight it receives and
put $s(D)=1-\rho(D)/b$.
Define $W_B$ and $\rho(D)$ for $D\in\cU_B$ by interchanging
$A$ and $B$, and put $s(D)=1-\rho(D)/a$ for these holes.
The total weight received by $\cU_A$ is $b|\cV_A|-W_A$, and
similarly for $\cU_B$. Thus
\begin{equation}\label{conservation}
 |\cU|-|\cV|=\sum_{D\in\cU}s(D)-W_A/b-W_B/a .
\end{equation}
If $H$ is $\K$-free and $\cU$ contains all holes, then $W_A=W_B=0$.

For $D\in\cU$, each mixed triple $I\subset D$ lies in
$h_I(\cU)-1$ other holes of $\cU$. To bound the weight received by
$D$ in terms of these degrees, define the \emph{degree--weight function}
\[
 \Phi(D)=\rho(D)+\frac14
   \sum_{\substack{I\in\binom D3\\ I\ \mathrm{mixed}}}
          \big(h_I(\cU)-1\big).
\]

\begin{lemma}\label{dw}
For every $D\in\cU$,
\begin{equation}\label{function}
 \Phi(D)\le
 \begin{cases}
 a-3 & \text{if }D\in\cU_A,\\
 b-3 & \text{if }D\in\cU_B.
 \end{cases}
\end{equation}
\end{lemma}
\begin{proof}
Let $D=Iu\in\cU_A$, where $I\in\binom A3$ and $u\in B$.
Fix $z\in A\setminus I$ and let $k$ be the number of members of
$\cU_A$ in $D\cup\{z\}$. The weight sent to $D$ is $1/k$ if
$Iz\in\cV_A$ and zero otherwise. The other $k-1$ holes meet $D$
in mixed triples. Conversely, each member of $\cU$ meeting $D$ in a mixed
triple determines a unique $z$. Thus $z$
contributes at most $1/k+(k-1)/4\le1$ to $\Phi(D)$ for $1\le k\le4$.
There are $a-3$ choices of $z$. Interchanging the parts gives the
other bound.
\end{proof}

When we sum over a subfamily $\mathcal W\subseteq\cU$, each
$2$-set $\{D,D'\}\subseteq\mathcal W$ for which $D\cap D'$ is a
mixed triple occurs twice in the degree sums, once at each hole.
Let $E(\mathcal W)$ be the number of such $2$-sets divided by
$\ell$. Thus
\begin{equation}\label{energy}
 E(\mathcal W)=\frac1\ell\sum_{I\ \mathrm{mixed}}
                       \binom{h_I(\mathcal W)}2.
\end{equation}
We keep the weights assigned on $\cU$ fixed when passing to
$\mathcal W$. If $d\le2$, Lemma~\ref{dw} gives $s(D)>0$ for
every $D\in\cU$. For $d>2$ we must allow for a possible loss on the
larger side. Write $x_+=\max\{x,0\}$.

\begin{corollary}\label{cost}
There are absolute constants $c>0$ and $0<\gamma<1/8$ such that
for every $\mathcal W\subseteq\cU$,
\begin{equation}\label{weightcost}
 \sum_{D\in\mathcal W}s(D)\ge
 cE(\mathcal W)-\gamma\binom a2(d-2)_+^2.
\end{equation}
\end{corollary}
\begin{proof}
Fix $1/9<\gamma<1/8$ and put $t=(d-2)_+$. By \eqref{function},
for $D\in\cU_A$ we have
\[
 s(D)\ge\frac{3-d}{b}+
 \frac1{4b}\sum_{\substack{I\in\binom D3\\ I\ \mathrm{mixed}}}
                   \big(h_I(\cU)-1\big).
\]
Divide the first term equally among the three mixed triples of $D$.
A triple $I$ of type $AAB$ with $h=h_I(\mathcal W)$ then
contributes at least
$\big((3-d)h/3+\tfrac12\binom h2\big)/b$ to the sum, since
$h_I(\cU)\ge h$. Completing the square gives
\[
 \frac{3-d}{3}h+\frac12\binom h2
 \ge\frac{h^2}4-\frac{th}3
 \ge\left(\frac14-\frac1{36\gamma}\right)h^2-\gamma t^2.
\]
The coefficient of $h^2$ is positive. There are $b\binom a2$
triples of type $AAB$, so their total loss is at most
$\gamma\binom a2t^2$. A triple of type $ABB$ contributes at least
$\big((3+d)h/3+\tfrac12\binom h2\big)/a\ge\binom h2/(4\ell)$.
Since $b\le\ell$ and $h^2\ge2\binom h2$, summing proves
\eqref{weightcost}.
\end{proof}

\subsection{Comparing a \texorpdfstring{$4$}{4}-graph with a Giraud graph}\label{counting}

Let $H$ be a $4$-graph on $[n]$ and let $G=G(A,B,M)$ with
$a,b>0$. Let $\cX$ be the family of all holes, $\cY$ the pure edges of $H$,
$\cP$ the rectangles in $H\setminus G$ and $\cN$ the rectangles
in $G\setminus H$. Their sizes are $X,Y,P,N$. A set of vertices in a subscript denotes restriction to $4$-sets
containing that set. For example, $X_p$ is the number of holes
through a $2$-set $p$. Put $h_I=h_I(\cX)$ for mixed triples $I$.
In this notation $e(G)-e(H)=X-Y+N-P$. For each $2$-set $p$ write
\[
 B_p=e(L_G(p))-e(L_H(p))=X_p-Y_p+N_p-P_p.
\]

For an internal $2$-set $p$, let $r_p$ be the length of the
two vectors indexed by $p$, so $r_p=b$ if $p\subseteq A$ and
$r_p=a$ if $p\subseteq B$. Put
\[
 m_p=\frac{r_p-|c_p|}{2},\qquad
 \lambda_p=\frac{m_p}{r_p},\qquad g_p=r_p-(n-r_p-2).
\]
To describe the link of $p=xy$, call the part containing $p$
$A$ and the other part $B$, transposing $M$ if necessary. In
this local notation $a$ may be smaller than $b$ and $d=|a-b|$.
Put $Z=A\setminus p$ and let $U_1,U_2$ be the classes of vertices
$u\in B$ on which $M_{xu}M_{yu}$ is $1$ and $-1$, respectively.
Then
\[
 L_G(p)=C(Z,B)\cup R,\qquad R=C(U_1,U_2).
\]
Thus $g_p=b-|Z|$ measures the difference between the sizes of
the two sides of the first cut, and $m_p=\min\{|U_1|,|U_2|\}$.
In particular, $m_p=0$ precisely when the two rows agree up to sign.

Call an internal $2$-set $p$ \emph{exceptional} if $\lambda_p<1/8$,
that is, if the two rows or columns differ in fewer than $r_p/8$
positions after a possible sign change. Let $\cM$ be the family
of exceptional $2$-sets and put $T=1+|\cM|$.

We shall mark the members of $\cM$ and sometimes additional
$2$-sets. Given the family $\cQ$ of marked $2$-sets, for any
family $\mathcal F$ of $4$-sets put
$\mathcal F_0=\{E\in\mathcal F:\binom E2\cap\cQ=\varnothing\}$.
For example, $X_{0,p}$ counts the holes in $\cX_0$ containing $p$.
Write
$h_I^0=h_I(\cX_0)$ for a mixed triple $I$, and put
\[
 E_0=E(\cX_0),\qquad J_0=P_0+N_0+E_0,\qquad
 \Delta_0=e(G_0)-e(H_0)=X_0-Y_0+N_0-P_0.
\]

Suppose $\cQ$ is a matching, so its members are mutually disjoint.
For $p\in\cQ$ let $b_p$ be the number of edges of $H$ containing
$p$ and no other member of $\cQ$, minus the corresponding number
for $G$. The contribution of $4$-sets containing two members is
\[
 W_2=\sum_{\{p,q\}\in\binom{\cQ}2}
            \big(H(p\cup q)-G(p\cup q)\big)\le\binom{|\cQ|}2.
\]
Grouping the $4$-sets according to whether they contain zero, one
or two members of $\cQ$ gives
\begin{equation}\label{bookkeeping}
 e(H)-e(G)=-\Delta_0+\sum_{p\in\cQ}b_p+W_2.
\end{equation}

\section{Proof of Theorem~\ref{kalai}}\label{finishing}

Let $H$ be a maximum $\K$-free $4$-graph on $[n]$ and let
$G=G(A,B,M)$ be a nearest Giraud graph to $H$, with $a\ge b$.
We have $e(H)\ge g(n)\ge e(G)$. To prove $e(H)\le e(G)$
we use the following five results, proved in order in
Sections~\ref{vertices}--\ref{linkproof}. All estimates are
uniform in $H$ and $G$.

\begin{lemma}\label{vertex}
If $H$ is a maximum $\K$-free $4$-graph or a maximum cocycle
and $G$ is a nearest Giraud graph, then, as $n\to\infty$,
\[
 a,b\sim\ell,\qquad S=o(\ell^4),\qquad
 \norm M_{\op}=o(\ell),\qquad
 \max_{v\in[n]}\deg_{H\sym G}(v)=o(\ell^3).
\]
\end{lemma}

We use Lemma~\ref{vertex} to control the links outside $\cM$ and to show that $\cM$ is a matching.

\begin{proposition}\label{matching}
For every $n\ge n_0$, $d\le2$, $\cM$ is a matching and
$1\le g_p\le4$ for every $p\in\cM$. Moreover,
\[
 T\le\ell^{o(1)},\qquad e(H)-e(G)=o(\ell^2),\qquad
 \max_{p\in\binom{[n]}2\setminus\cM}\deg_{H\sym G}(p)=o(\ell^2).
\]
\end{proposition}

Take $\cQ=\cM$ in \eqref{bookkeeping}. We first compare the edges avoiding $\cM$.

\begin{proposition}\label{outside}
For every $n\ge n_0$, $\Delta_0\ge0$, with equality if and only
if $H_0=G_0$. Moreover, $0\le e(H)-e(G)=O(T^2)$.
\end{proposition}

By Proposition~\ref{outside}, changing entries of $M$ can increase $e(G)$ by at most $O(T^2)$.

\begin{lemma}\label{variations}
For every $n\ge n_0$ and every $p\in\cM$ the following hold.
\begin{enumerate}
\setlength{\itemsep}{1pt}
\setlength{\parskip}{0pt}
\item If $m_p=0$, then $g_p=1$ and $\cM=\{p\}$.
\item If $g_p\ge3$, then $m_p\ge2$.
\item If $q\in\cM$ lies in the other part, then
$\max\{m_p,m_q\}>\ell^{1/4}$.
\end{enumerate}
\end{lemma}

It remains to bound the gain on $4$-sets containing one or two members of $\cM$.

\begin{proposition}\label{linkfinal}
For every $n\ge n_0$ the following hold.
\begin{enumerate}
\item If $\cM=\{p\}$, $m_p=0$ and $g_p=1$, then $L_H(p)$ is bipartite.
\item If $m_p>0$ for every $p\in\cM$, then for an absolute constant $c>0$,
\[
 \sum_{p\in\cM}b_p+W_2\le\frac{\Delta_0}{1+c}.
\]
If $\Delta_0=0$ and $\sum_{q\in\cM} b_q+W_2=0$, then
$L_H(p)\subseteq L_G(p)$ for every $p\in\cM$.
\end{enumerate}
\end{proposition}

\begin{proof}[Proof of Theorem~\ref{kalai}]
Let $n\ge n_0$. By Proposition~\ref{matching}, we may apply
\eqref{bookkeeping} with $\cQ=\cM$.

Suppose first that $m_p>0$ for every $p\in\cM$, including the
case $\cM=\varnothing$. By Propositions~\ref{outside} and
\ref{linkfinal}(2),
\[
 0\le e(H)-e(G)=-\Delta_0+\sum_{p\in\cM}b_p+W_2
 \le-\frac{c}{1+c}\Delta_0\le0.
\]
Thus $\Delta_0=0$ and $\sum_p b_p+W_2=0$. It follows that
$H_0=G_0$ and $L_H(p)\subseteq L_G(p)$ for every $p\in\cM$.
Hence $H\subseteq G$, and equality of the edge counts gives $H=G$.

Now suppose $m_p=0$ for some $p\in\cM$. Lemma~\ref{variations}(1)
gives $\cM=\{p\}$ and $g_p=1$. Write $p=xy\subseteq A$,
interchanging the parts if necessary.
Then $b-(a-2)=1$, so $a=b+1$. Since $m_p=0$,
$L_G(p)=C(A\setminus p,B)$ is a balanced cut on $2b-1$ vertices.
By Proposition~\ref{linkfinal}(1), $L_H(p)$ is bipartite. If its
parts have sizes $u$ and $2b-1-u$, then
\[
 e(L_H(p))\le u(2b-1-u)\le b(b-1)=e(L_G(p)).
\]
Equality throughout requires that the parts have sizes $b-1$ and
$b$ and that all edges between them be present. Here $W_2=0$ and
$b_p=e(L_H(p))-e(L_G(p))\le0$. By \eqref{bookkeeping} and
Proposition~\ref{outside}, $0\le e(H)-e(G)=b_p-\Delta_0\le0$.
Thus $H_0=G_0$ and $L_H(p)$ is a balanced cut.

In both cases,
\[
 g(n)\le f(n,4)\le\ex(n,\K)=e(H)=e(G)\le g(n).
\]
In the second case, change a row sign if necessary so that rows
$x,y$ coincide. Deleting row $x$ leaves a square matrix $V$ of
order $b$. By \eqref{gram}, $e(G)=g(n)$ implies that $M$ minimizes
$S_A$ at these dimensions. Since row $x$ contributes at least
$c_{xy}^2=b^2$ to $S_A$, \eqref{signvariance} gives, for every
unit vector $v\in\mathbb R^b$,
\[
 b^2\le\min_{w\in\{-1,1\}^b}\|Vw\|^2
      \le b(b-2)+2\|Vv\|^2.
\]
Thus $\|Vv\|^2\ge b$ for every unit vector $v$, so each eigenvalue
of $V^{\mathsf T}V$ is at least $b$. Their sum is the sum of the
squares of all entries of $V$, namely $b^2$. Hence
$V^{\mathsf T}V=bI$, so $V$ is a Hadamard matrix. Since
$H_0=G_0$ and $L_H(p)$ is a balanced cut, $H\in\mathcal L_n$.

Conversely, every Giraud graph with $g(n)$ edges is a maximum
cocycle. If $\mathcal L_n\ne\varnothing$, then $n=2m+1$ for a
Hadamard order $m\ge8$ since $n\ge17$. By Lemma~\ref{duplication},
each member of $\mathcal L_n$ is also a cocycle with $g(n)$ edges.
Thus all the listed graphs are extremal in both problems.
\end{proof}

\section{Proof of Lemma~\ref{vertex}}\label{vertices}

Let $H$ be a maximum cocycle or a maximum $\K$-free $4$-graph
and let $G$ be a nearest Giraud graph to $H$. The stability
theorems of Mackey and Wang bound $|H\sym G|$. To bound
$\deg_{H\sym G}(z)$ for each vertex $z$, we use their eight-vertex
inequalities with a sampling distribution that assigns extra
weight to $z$.

Write $\overline F=\binom V4\setminus F$ for the complement of a
$4$-graph $F$ on $V$. A \emph{cover} on $V$ is a family
$U\subseteq\binom V4$ such that every $5$-subset of $V$ contains
a member of $U$. In the two stability theorems below, $\eps\ge0$
and $C$ is an absolute constant.

Mackey~\cite{Ma} proved the following stability theorem for
triple colorings. Let $n\ge4$ and color the triples of $[n]$ red
or blue. Suppose at most $(5/16+\eps)\binom n4$ of the $4$-sets
are even. A \emph{switch} reverses the colors of all triples
containing a specified $2$-set. After a sequence of switches, one
can recolor at most $C\sqrt{\eps+1/n}\binom n3$ triples so that
the odd $4$-sets form a Giraud graph.

Wang~\cite{Wa} proved the following stability theorem for covers.
Let $n\ge5$ and let $U$ be a cover on $[n]$ with
$|U|\le(5/16+\eps)\binom n4$. Then there is a Giraud graph $G'$
on $[n]$ such that
\[
 |U\sym\overline{G'}|\le C\sqrt{\eps+1/n}\binom n4.
\]

We next state the two eight-vertex inequalities, both based on
the flag algebra method of Razborov~\cite{Ra}. Let $\cE_8$ consist
of all Giraud graphs on $[8]$ and all $4$-graphs obtained from
one of them by toggling the $4$-sets through a single triple
contained in one part. Every member of $\cE_8$ is a cocycle by
Section~\ref{notation}.

For a $4$-graph $F$ on $[8]$ and $0\le r\le6$, put
$k_r=\floor{(8-r)/2}$. Choose $(R,I,J)$ uniformly among the
triples of mutually disjoint subsets of $[8]$ of sizes $r,k_r,k_r$,
respectively. We call $R$ the \emph{root} and order its vertices.
The \emph{flag} on $R\cup I$ is the induced $4$-graph $F[R\cup I]$
with the vertices of $R$ labeled in this order and those of $I$
unlabeled. Two flags are identified if there is an isomorphism
preserving the root labels. We use the same order of $R$ for
both flags.

For a cover $U$ on $[8]$, let $f_r(U;R,I)$ be the vector assigned
to the flag on $R\cup I$ in Wang's certificate~\cite{WaData}.
For each isomorphism class of $U[R]$, the certificate fixes a
labeled representative. Choose the order of $R$ uniformly among
those giving this representative. We take $f_r$ to be zero
when the certificate has no block for that root type. Define
\[
 P_r(U)=\E_{R,I,J}\langle f_r(U;R,I),f_r(U;R,J)\rangle,
 \qquad r\in\{1,3,5,6\},
\]
where the expectation includes the choice of the root order.
Write $\ind_{\mathcal D}$ for the indicator of an event $\mathcal D$.
Wang~\cite{Wa} proved that every cover $U$ on $[8]$ satisfies
\[
 \frac{|U|}{70}-\frac5{16}
 \ge \sum_{r\in\{1,3,5,6\}}P_r(U)
     +10^{-7}\ind_{\{\overline U\notin\cE_8\}}.
\]

For a cocycle $F$ on $[8]$, choose the order of $R$ uniformly
among all $r!$ orders. Form the vector $g_r(F;R,I)$ from
Mackey's certificate~\cite{MaData}. Each term with root size $r$
has a weight $w>0$ and a function $u$ of the flag, extended by
zero to flags with other root types. Its coordinate in $g_r$ is
$\sqrt w\,u$ for $r<6$ and $\sqrt{6!\,w}\,u$ for $r=6$.
Put
\[
 Q_r(F)=\E_{R,I,J}\langle g_r(F;R,I),g_r(F;R,J)\rangle,
 \qquad r\in\{0,2,4,6\}.
\]
In this notation, Mackey's inequality~\cite{Ma} for the $70-e(F)$
even $4$-sets is
\[
 \frac{11}{16}-\frac{e(F)}{70}
 \ge \sum_{r\in\{0,2,4,6\}}Q_r(F)
     +10^{-5}\ind_{\{F\notin\cE_8\}}.
\]

Let $H$ be a $4$-graph on $[n]$. Given a probability distribution
$\mu$ on $[n]$, choose $X_1,\ldots,X_8$ independently with law
$\mu$. Define a random $4$-graph on the eight positions by
\[
 H_8=\left\{I\in\binom{[8]}4:\{X_i:i\in I\}\in H\right\}.
\]
In particular, a $4$-set of positions with a repeated label is
never an edge of $H_8$.

\begin{lemma}\label{input}
Let $H$ be a $4$-graph on $[n]$.

\textup{(i)} If $H$ is a maximum cocycle or a maximum $\K$-free
$4$-graph and $G$ is a nearest Giraud graph to $H$, then
\begin{equation}\label{stability}
 |H\sym G|=O(n^{7/2}).
\end{equation}

\textup{(ii)} If $H$ is $\K$-free, then for every probability
distribution $\mu$ on $[n]$,
\begin{equation}\label{gap}
 \frac{\E\,e(H_8)}{70}\le
 \frac{11}{16}-\kappa\Pr(H_8\notin\cE_8)
\end{equation}
with $\kappa=10^{-7}$. If $H$ is a cocycle, we may take
$\kappa=10^{-5}$.
\end{lemma}

\begin{proof}
(i) In either extremal problem, $e(H)\ge g(n)$ since every
Giraud graph is a cocycle. By Lemma~\ref{lower} and
\eqref{Uexp}, for every $n\ge n_0$,
\[
 e(H)\ge g(n)=\frac{11}{16}\binom n4+\frac{n^3}{32}+o(n^3)
             >\frac{11}{16}\binom n4.
\]
Hence $|\overline H|<(5/16)\binom n4$.

If $H$ is a maximum cocycle, take a coloring whose odd $4$-sets
are the edges of $H$, as constructed before \eqref{translation}.
Its even $4$-sets form $\overline H$, so Mackey's stability
theorem applies with $\eps=0$. A switch preserves every parity,
since each $4$-set contains either zero or two triples through
the specified $2$-set. Recoloring a single triple changes the
parity of exactly $n-3$ of the $4$-sets. Thus the resulting
Giraud graph $G'$ satisfies
\[
 |H\sym G'|\le (n-3)\frac C{\sqrt n}\binom n3
              =\frac{4C}{\sqrt n}\binom n4.
\]
If $H$ is a maximum $\K$-free $4$-graph, then $\overline H$
is a cover. Wang's stability theorem with $\eps=0$ gives a Giraud
graph $G'$ with
$|H\sym G'|=|\overline H\sym\overline{G'}|\le(C/\sqrt n)\binom n4$.
Since $|H\sym G|\le |H\sym G'|$ in either case, this proves
\eqref{stability}.

(ii) If $H$ is $\K$-free, so is $H_8$. If $H$ is a cocycle,
so is $H_8$. Indeed, a $5$-set of positions with five distinct
labels inherits its edges from $H$. With exactly four distinct
labels, only two $4$-subsets have distinct labels and they have
the same image, so either both or neither are edges. With fewer
than four distinct labels there are no edges.

We show that the flag products have nonnegative expectation.
Fix $R,I,J$ and let $\mathcal A$ record the labels $X_i$ for
$i\in R$ and the common root order. This order depends only on
the labels in $R$ and independent randomness. Let $Y_I,Y_J$
denote the two flag vectors for $U=\overline{H_8}$ in Wang's
inequality or for $F=H_8$ in Mackey's inequality. Conditional on
$\mathcal A$, the vectors depend on disjoint sets of independent
labels, those in $I$ and in $J$, and have the same distribution.
Consequently,
\[
 \E\big[\langle Y_I,Y_J\rangle\mid\mathcal A\big]
   =\big\|\E[Y_I\mid\mathcal A]\big\|^2\ge0.
\]
This uses disjointness of the positions and allows their labels
to coincide. Averaging gives $\E P_r(\overline{H_8})\ge0$ and,
for cocycles, $\E Q_r(H_8)\ge0$.

Apply Wang's inequality to the cover $U=\overline{H_8}$. Since
$|U|=70-e(H_8)$, taking expectations gives \eqref{gap} with
$\kappa=10^{-7}$. For a cocycle, taking expectations in Mackey's
inequality with $F=H_8$ gives \eqref{gap} with $\kappa=10^{-5}$.
\end{proof}

\begin{proof}[Proof of Lemma~\ref{vertex}]
Take any sequence $n\to\infty$ and let $H$ be a maximum cocycle
or a maximum $\K$-free $4$-graph on $[n]$. Choose a nearest Giraud
graph $G=G(A,B,M)$ to $H$ with $a\ge b$. All estimates for
vertices, $2$-sets and triples below are uniform over the indicated
choices.
By \eqref{gram}, \eqref{balance}, \eqref{stability}
and Lemma~\ref{lower}, we have
\begin{equation}\label{basic}
 e(H)/\binom n4\to11/16,\quad a,b\sim\ell,\quad
 S=o(\ell^4),\quad \norm M_{\op}=o(\ell).
\end{equation}
For the last assertion, use $\norm M_{\op}^2\le b+\sqrt{2S_A}$
from Section~\ref{notation}. In particular, the absolute value
of the sum of the entries of any submatrix, even after arbitrary sign changes
of rows and columns, is at most $\sqrt{ab}\,\norm M_{\op}=o(\ell^2)$.

Replacing a vertex by a copy of another, with no edge containing
both copies, preserves both classes. Replacing a minimum-degree vertex by a copy of a
maximum-degree vertex shows that the degree difference is at
most $\binom{n-2}2$. Thus all degrees divided by $\binom{n-1}3$
tend uniformly to $11/16$.

Fix $z\in[n]$ and assign mass $t\in(0,1/2)$ to $z$, distributing
the rest uniformly over $[n]\setminus\{z\}$. Let
$N_z=|\{i\in[8]:X_i=z\}|$. Consider any four positions. If exactly
one of their labels is $z$, the conditional edge probability is
$11/16+o(1)$ by the degree estimate above. If none is $z$, the
same holds by \eqref{basic}, since deleting $z$ changes the edge
density by $O(1/n)$. In both cases the remaining labels are
distinct with probability $1-O(1/n)$. The probability that at
least two of the four labels are $z$ is at most $6t^2$. Thus
$\E\,e(H_8)/70\ge11/16-O(t^2)-o(1)$. Since
$\Pr(N_z=1)=8t(1-t)^7$, \eqref{gap} gives
\[
 \Pr(H_8\notin\cE_8\mid N_z=1)
 \le \frac{O(t^2)+o(1)}{8\kappa t(1-t)^7}.
\]
Given $N_z=1$, the position of $z$ is uniform on $[8]$ and the
other seven labels are independent and uniform on $[n]\setminus\{z\}$.
Hence the left-hand side is independent of $t$. Let $n\to\infty$
and then $t\to0$. Since the seven other labels are distinct with
probability $1-O(1/n)$, $z$ and seven uniformly chosen distinct
other vertices induce a member of $\cE_8$ with probability $1-o(1)$.
By \eqref{basic}, each choice of parts for these seven vertices
has probability bounded away from zero, so we may prescribe their parts.

On a random sample of any fixed size from each part avoiding $z$,
with probability $1-o(1)$ the graphs $H$ and $G$ agree on all
sampled $4$-sets and every
seven vertices together with $z$ give a member of $\cE_8$.
In any presentation of a member of $\cE_8$, six independent
vertices must belong to one part. Indeed, if the smaller of their
two intersection sizes with the parts is $1$, $2$ or $3$, then
they span $10$, $8$ or $6$ ordinary edges, respectively, before a
toggle, which can remove at most three.

It follows that on seven sampled vertices of $A$, the triples
forming edges with $z$ are either none, all, or precisely those
containing a given $2$-set. Indeed, the seven lie on one side, and
a toggle at a triple of the seven would create a pure edge there.

Now take nine random vertices of $A$ and partition them into three
triples. On the event just described, if the first two are in the link, every $7$-set
containing them has full link, since they are disjoint. Fullness
passes to any $7$-set sharing six vertices with a full one.
Thus the third triple is in the link as well. Pass to a subsequence
on which the fractions of triples in $\binom{A\setminus\{z\}}3$
and $\binom{B\setminus\{z\}}3$ that form edges with $z$ tend to
$\alpha$ and $\beta$, respectively. Three independent uniform triples
in $A$ avoiding $z$ are disjoint with probability $1-o(1)$. Thus
the pattern $1,1,0$ has limiting probability $\alpha^2(1-\alpha)=0$.
Similarly $\beta^2(1-\beta)=0$, so $\alpha,\beta\in\{0,1\}$.

If $\alpha=0$, take six vertices of $A$ and one of $B$. With
probability $1-o(1)$ the six are independent and force their
side. The vertex $z$ joins them because all its triples there
are absent. The vertex in $B$ lies opposite, since all twenty
ordinary edges through it and three of the six are present.
No toggle at $z$ and two of the six is possible, as it would
create a pure edge. Thus $zAAB$ is present almost everywhere.

If $\alpha=1$, extend a random $zAAAB$ to eight vertices to
obtain parity with probability $1-o(1)$. The two $4$-sets
$zAAA$ and $AAAB$ are both present with this probability.
Consequently the graph $ij\mapsto H(ziju)$ on $A\setminus\{z\}$
has even triangle sums except on $o(\ell^3)$ triangles on average
over $u\in B\setminus\{z\}$. For a pivot $i$ the cut given by $j\mapsto H(ziju)$
with pivot bit zero disagrees on exactly one $2$-set per odd
triangle through $i$. Averaging over the pivot gives a cut with
$o(\ell^2)$ disagreements on average over $u$. Hence at most a
fraction $1/2+o(1)$ of the choices of $ij\in\binom{A\setminus\{z\}}2$
and $u\in B\setminus\{z\}$ give $ziju\in H$. The analogous facts
hold for $\beta$.
If $\alpha=\beta=1$, the limiting normalized degree at
$z$ is at most $1/4+(3/4)/2=5/8$. If $\alpha=\beta=0$, all but
$o(\ell^4)$ rectangle edges avoiding $z$ form a clique with $z$,
whereas \eqref{basic} gives $\Omega(\ell^4)$ such edges. Both
cases are impossible.

Suppose $\alpha=0$, $\beta=1$. Place $z$ in $A$. In the following
identities other sampled vertices avoid $z$ and addition is in
$\F$. Put $h_i(u,v)=H(ziuv)$ for $i\in A$, $u,v\in B$.
By parity on $ziuvw$ and $zijuv$, respectively, almost everywhere
\[
 h_i(u,v)+h_i(u,w)+h_i(v,w)=0,\qquad
 h_i(u,v)+h_j(u,v)=G(ijuv).
\]
These uses of parity follow from membership in $\cE_8$ by extending
a random $5$-set to eight vertices. Write $M_{iu}=(-1)^{s_{iu}}$.
Choose $i$ with both average error fractions $o(1)$ and then $w$
with the first error fraction $o(1)$. Setting
$s_{zu}=s_{iu}+h_i(u,w)$, with arbitrary value at $w$, gives
rectangle bit $h_i(u,w)+h_i(v,w)$ against row $i$. This agrees
with $h_i(u,v)$ almost everywhere. Against row $j$ it adds
$G(ijuv)$ to that bit, giving $h_j(u,v)$ almost everywhere.
The other link types already have the required indicators. In the other
case reconstruct a column. Relocating $z$ and changing its signs
leaves all other $4$-sets unchanged. The minimality of $G$
proves the claim by choosing a vertex of largest error and taking
a subsequence if necessary.
\end{proof}

\section{Proof of Proposition~\ref{matching}}\label{twosets}

Until we use the bound on gaps between Hadamard orders, we allow
$H$ to be a maximum cocycle or a maximum $\K$-free $4$-graph
as in Section~\ref{vertices}.

Define $\eps$ by
\begin{equation}\label{accuracy}
 \frac{d+2}{\ell}+\frac{\norm M_{\op}}{\ell}
        +\frac{\max_v\deg_{H\sym G}(v)}{\ell^3}=\eps^2 .
\end{equation}
By Lemma~\ref{vertex}, $\eps=o(1)$.

\begin{lemma}\label{cross}
For an absolute constant $c>0$ and every crossing $2$-set $p$,
\[
 X_p+N_p-P_p\ge c(X_p+N_p+P_p)-O(\eps^2\ell^2).
\]
\end{lemma}
\begin{proof}
Fix $p=xu\in A\times B$. On rows $y\in A\setminus\{x\}$ and
columns $v\in B\setminus\{u\}$, put $R_{yv}=H(xyuv)$ and
$\sigma_{yv}=M_{xu}M_{yu}M_{xv}M_{yv}$.
The prescribed ones are the negative entries of $\sigma$.
Write $X_p=X_A+X_B$ according as the hole is $xyzu$ or $xuvw$.
The sum of the absolute column sums of $\sigma$ is $O(\eps^2\ell^2)$
by \eqref{accuracy} applied to the column of $M$ indexed by $u$,
and the same holds for the rows. Also
\[
 \sum_{y<z}|c_{yz}|\le a\norm{MM^{\mathsf T}}_F
 \le a\norm M_{\op}\norm M_F=O(\eps^2\ell^3).
\]

In column $v$, let $I_v$ and $O_v$ count the $2$-sets $yz$ of
row indices with $\sigma_{yv}=-\sigma_{zv}$ for which the two
entries of $R$ are both one and both zero, respectively. For each
$yz$ counted by $I_v$ we have $yzuv\in G$. Thus $xyzu$ is a hole unless $yzuv$ or $xyzv$ is
missing. The exceptions number $O(\eps^2\ell^3)$ by \eqref{accuracy}
at $u,x$. Each hole $xyzu$ can occur in at most
$(b+|c_{yz}|)/2$ columns, since $M_{yv}M_{zv}$ must be opposite to
$M_{yu}M_{zu}$. Hence
$\sum_v I_v\le(\ell/2)X_A+O(\eps^2\ell^3)$.

Let $d_v$ be the distance in entries from column $v$ to the nearer
of its two sign classes, identified with their indicators.
Up to a total error $O(\eps^2\ell^3)$ we may use $\ell/2$ for
both class sizes in the following counts, by the bound on column
sums. If $i,j$ are the numbers of errors in the two classes
relative to either choice, the number of $2$-sets of rows with
opposite signs and equal entries of $R$ is $(\ell/2)(i+j)-2ij$
up to this error. For the nearer choice $i+j=d_v\le(a-1)/2$,
so this is at least $\ell d_v/4$ up to the same total error.
For the prescribed choice each lost one contributes the size of
the positive class to $O_v-I_v$, and each added one subtracts
the size of the negative class. The contributions from two erroneous entries of opposite signs cancel. Therefore
\[
 \frac\ell4\sum_v d_v
 \le 2\sum_v I_v+\frac\ell2(N_p-P_p)+O(\eps^2\ell^3)
 \le \frac\ell2(2X_A+N_p-P_p)+O(\eps^2\ell^3).
\]
Add the transposed bound. The total distance to the chosen column
and row classes is at most $4(X_p+N_p-P_p)+O(\eps^2\ell^2)$.
The two resulting matrices disagree precisely where the chosen
signs differ. Each column opposing the majority row choice gives at
least $(a-1)/2$ disagreements. Thus using that common sign throughout
costs at most a constant times the total distance. Flipping $M_{xu}$
exchanges the two common signs and changes only rectangles through
$p$. By the choice of $G$ the prescribed sign is at least as good.
This bounds $N_p+P_p$, and hence also $X_p$, as required.
\end{proof}

For an internal $2$-set $p=xy$, use the local notation of
Section~\ref{counting}, so $p\subseteq A$, $Z=A\setminus p$
and $R=C(U_1,U_2)$. We study the graph $L=L_H(p)\setminus R$.
Write $F=L[Z]$, $D=L[B]$ and $C_z=N_L(z)\cap B$ for $z\in Z$.
In particular,
\begin{equation}\label{Lcount}
 e(L)=e(F)+e(D)+\sum_{z\in Z}|C_z|=|Z|b-X_p+Y_p+P_p.
\end{equation}
Call the following triangles of $L$ \emph{tested triangles}.
The right column gives the possible missing edges in $H$.
\begin{equation}\label{tests}
\begin{array}{lll}
\mathrm{I}&zz'u&xzz'u,\ yzz'u\\
\mathrm{II}&uvw&xuvw,\ yuvw\\
\mathrm{III}&zuv,\quad M_{zu}M_{zv}M_{xu}M_{xv}=-1
   &xzuv,\ yzuv
\end{array}
\end{equation}
Here $z,z'\in Z$ and $u,v,w\in B$. In III the same test holds
with $y$ in place of $x$ since $uv\notin R$. In every row at
least one indicated edge is missing by $\K$-freeness. For fixed
$p$ a missing edge specifies the triangle, since it contains just
one endpoint of $p$ and the three triangle vertices. In I and II of \eqref{tests}
it lies in $\cX$, and in III it lies in $\cN$. Their total number
is $O(\eps^2\ell^3)$ by \eqref{accuracy}. In particular
\begin{equation}\label{fewinter}
 \sum_{zz'\in F}|C_z\cap C_{z'}|=O(\eps^2\ell^3).
\end{equation}

\begin{lemma}\label{inside}
For every internal $2$-set $p$,
\begin{align}
 X_p-Y_p&\ge \frac{X_p^2}{2b^2}-O(\eps^2\ell^2),\label{q}\\
 P_p&\le(1-\lambda_p/2)(X_p-Y_p)+O(\eps\ell^2).\label{gain}
\end{align}
Moreover, if $e(L)\ge |Z|b-o(\ell^2)$, then $L$ differs in $o(\ell^2)$ $2$-sets
from a cut with sides $Z_1\cup B_1,Z_2\cup B_2$, where $Z=Z_1\sqcup Z_2$,
$B=B_1\sqcup B_2$. After passing to a subsequence and labeling the sides suitably,
\[
 (|Z_1|,|Z_2|,|B_1|,|B_2|)/\ell\longrightarrow(1-r,r,r,1-r)
 \quad\text{for some }0\le r\le1/2 .
\]
If $r>0$, then $\lambda_p=o(1)$ along this subsequence.
\end{lemma}

\begin{proof}
For each $u\in B$, at most $(a-3)h_{xyu}-\binom{h_{xyu}}2$
members of $\binom Z2$ meet the set of missing completions of $xyu$. Hence
\[
 bY_p\le(a-3)X_p-\sum_{u\in B}\binom{h_{xyu}}2+
                  \sum_{zz'\in F}|C_z\cap C_{z'}|.
\]
Now \eqref{q} follows by Cauchy's inequality, \eqref{accuracy} and
\eqref{fewinter}.

\medskip
\noindent\textit{Claim 1.}
For some $0\le r\le1/2$, all but $O(\eps b)$ rows $z\in Z$ satisfy
$|C_z|\le(1-r)b$, and
\begin{equation}\label{Dcap}
              P_p/\ell^2\le (1-\lambda_p/2)r(1-r)+O(\eps).
\end{equation}

\smallskip
For $i=1,2$, delete from $D[U_i]$ all vertices in more than
$\eps b^2$ triangles. By II we delete $O(\eps b)$ vertices.
Let $D_i$ be the resulting graph and $\Delta_i$ its maximum degree
(zero for the empty graph). A neighborhood of size $\Delta_i$
spans at most $\eps b^2$ edges. Summing degrees outside it gives
$e(D_i)\le\Delta_i(|U_i|-\Delta_i)+\eps b^2$.
Put $\xi_z(v)=M_{xv}M_{zv}$ and write $N_i(u)=N_{D_i}(u)$.
By \eqref{accuracy},
\[
 \sum_{z\in Z}\sum_{u\in V(D_i)}
     \left|\sum_{v\in N_i(u)}\xi_z(v)\right|
 \le \sqrt{|Z|}\,\norm M_{\op}\sum_u\sqrt{|N_i(u)|}
 =O(\eps^2 b^3).
\]
Call $z$ good if the sum over $u$ is at most $\eps b^2$ for both
$i$ and there are at most $\eps b^2$ triangles of type III at $z$.
All but $O(\eps b)$ rows are good.

Fix a good row $z$. Up to an error $O(\eps b^2)$, half the edges
of $D_i$ have opposite $\xi_z$-signs. All but $\eps b^2$ of these
meet $U_i\setminus C_z$ by III. Summing the opposite-sign degrees
on this set gives at most $\Delta_i|U_i\setminus C_z|/2+O(\eps b^2)$
by the same bound on the sum over $u$. Consequently
\[
 e(D_i)\le\Delta_i\min\{|U_i|-\Delta_i,|U_i\setminus C_z|\}
                                           +O(\eps b^2).
\]
Choose a good $z$ with $|C_z|$ largest. Put
$s_i=\min\{|U_i|/2,|U_i\setminus C_z|\}$ and $r=(s_1+s_2)/b$.
Every good row has size at most $(1-r)b$. The last product is at
most $s_i(|U_i|-s_i)$, by the quadratic maximum if $s_i=|U_i|/2$,
and otherwise by considering $\Delta_i\le |U_i|-s_i$ and
$\Delta_i>|U_i|-s_i$. Since $D$ has no edge between the classes,
\[
 P_p\le\sum_i s_i(|U_i|-s_i)+O(\eps b^2)
 =r(1-r)b^2-s_1(|U_2|-s_2)-s_2(|U_1|-s_1)+O(\eps b^2).
\]
The two subtracted terms sum to at least $\lambda_p rb^2/2$.
This proves \eqref{Dcap}.

\medskip
\noindent\textit{Claim 2.}
For the same $r$,
\begin{equation}\label{Fcap}
                   (X_p-Y_p)/\ell^2\ge r(1-r)-O(\eps).
\end{equation}

\smallskip
We use a randomized form of the argument of Motzkin and
Straus~\cite{MS}. Start with weight $1/|Z|$ on each vertex of $F$.
Whenever two nonadjacent vertices $i,j$ have positive weights
$x_i,x_j$, move their combined weight to $i$ with probability
$x_i/(x_i+x_j)$ and to $j$ otherwise. Both the weights and their
products on edges are preserved in conditional expectation.
The final weights $w_z$ are supported on a clique and satisfy
\begin{equation}\label{merge}
 \E w_z=1/|Z|,\qquad \E w_zw_{z'}=1/|Z|^2\quad(zz'\in F).
\end{equation}

Write $q_z=|C_z|/b$. Assign each $u\in B$ to a good row of
largest positive final weight among those containing $u$, if
there is one. Let $q'_z$ be the number of vertices of $B$ assigned to $z$, divided by $b$.
Then $q'_z\le\min\{q_z,1-r\}$ and $\sum_z q'_z\le1$. We claim
\begin{equation}\label{lost}
                    \E\sum_z w_z(q_z-q'_z)=O(\eps).
\end{equation}
The rows that are not good contribute $O(\eps)$ by \eqref{merge}. For each $u$ let
$A_u,\mu_u$ be the sum and maximum of the incident good weights,
both zero if there are none. Since their support is a clique and each is at most $\mu_u$,
\[
 (A_u-\mu_u)^2\le A_u^2-\sum_{\substack{z\ \mathrm{good}\\u\in C_z}} w_z^2
 \le 2\sum_{\substack{zz'\in F\\u\in C_z\cap C_{z'}}} w_zw_{z'}.
\]
By \eqref{merge} and \eqref{fewinter} the mean over $u$ of the
expected right side is $O(\eps^2)$. Cauchy's inequality gives
\eqref{lost}.

Since the support is a clique, \eqref{merge} and \eqref{lost} give
\begin{align*}
 1-\frac{X_p-Y_p}{\ell^2}
 &=\frac1{|Z|}\sum_z q_z+\frac{e(F)}{|Z|^2}+O(\eps^2)\\
 &=\frac12+\frac12\,\E\left(\sum_z(q'_z)^2
                   -\sum_z(w_z-q'_z)^2\right)+O(\eps)\\
 &\le\frac12+\frac12\big((1-r)^2+r^2\big)+O(\eps).
\end{align*}
The last bound follows by concentrating unit mass in two
coordinates subject to the cap $1-r$. This proves \eqref{Fcap},
and the two claims give \eqref{gain}.

\medskip
\noindent\textit{The equality case.}
Suppose $e(L)\ge |Z|b-o(\ell^2)$. Pass to a subsequence on which
$r$ converges and denote its limit by $r$ as well. By \eqref{Lcount},
\eqref{Dcap} and \eqref{Fcap},
\[
  P_p/\ell^2,\ (X_p-Y_p)/\ell^2\longrightarrow r(1-r),
  \qquad \lambda_p=o(1)\quad\text{if }r>0 .
\]
Thus the two largest $q'_z$ tend in probability to $1-r,r$,
and the corresponding weights have the same limits. Indeed,
the sum of squares attains its upper bound up to $o(1)$ in
probability, and $\sum_z(w_z-q'_z)^2$ tends to zero. If the
largest coordinate is $x$, the square sum is at most both $x$
and $x^2+(1-x)^2$. The first bound gives $x\ge1/2-o(1)$ in
probability. The second and the cap give $x\to1-r$. The remaining square
sum is at most the second coordinate times $1-x$. This proves
the assertion also at $r=0,1/2$.

By \eqref{merge}, $e(F)/|Z|^2=\E(1-\sum w_z^2)/2\to r(1-r)$.
If $r=0$ this gives the cut $Z,B$ by \eqref{Lcount}. Assume $r>0$.
We show that for all but $o(\ell^2)$ edges $zz'\in F$,
$|C_z\sym C_{z'}|=b-o(\ell)$ and $d_F(z)+d_F(z')=|Z|+o(\ell)$.
Indeed, since $\E\sum_z(w_z-q'_z)^2=o(1)$ and $\sum_z w_z^2\le1$,
Cauchy's inequality gives $\E\sum_z w_z|w_z-q'_z|=o(1)$. By \eqref{lost}
we may replace $q'_z$ by $q_z$. Since
$\E w_z(1-w_z)=d_F(z)/|Z|^2$ by \eqref{merge}, we obtain
\[
 \frac1{|Z|}\sum_z\left|\frac{d_F(z)}{|Z|}-(1-q_z)\right|=o(1).
\]
Also
\[
 \frac1{|Z|^2}\sum_{zz'\in F}|q_z+q_{z'}-1|
 =\E\sum_{zz'\in F}w_zw_{z'}|q_z+q_{z'}-1|=o(1),
\]
since the two leading weights exhaust the mass and their original
$q$-values tend to $1-r,r$ by \eqref{lost}. Together with
\eqref{fewinter} these estimates prove the assertion. In fact, replacing $|q_z+q_{z'}-1|$
in the last display by $|\max\{q_z,q_{z'}\}-(1-r)|$ gives the same
limit. Thus for almost every $zz'\in F$, the values
$q_z=|C_z|/b$ and $q_{z'}=|C_{z'}|/b$ are $1-r+o(1)$ and
$r+o(1)$ in some order.

Choose such an edge whose endpoints are each incident to only
$o(\ell)$ exceptional edges. Almost all neighbors of either
endpoint have their sets within $o(\ell)$ of the complement of
its set. The two target sets differ on $b-o(\ell)$ entries, so the
neighborhoods intersect in $o(\ell)$ vertices. By the degree sum
they also miss only $o(\ell)$ vertices. They give
classes $Z_1,Z_2$ of sizes $(1-r+o(1))\ell,(r+o(1))\ell$.
Taking one endpoint's set and its complement as $B_1,B_2$ in the
appropriate order, almost every $z\in Z_i$ satisfies
$|C_z\sym B_{3-i}|=o(\ell)$. By \eqref{fewinter} there are only
$o(\ell^2)$ edges within the $Z_i$, so $F$ contains all but
$o(\ell^2)$ edges of $C(Z_1,Z_2)$ by the edge count.

There are $o(\ell^2)$ edges of $D$ inside each
$B_i$. Indeed, for $U=Z_{3-i}$ we have
\[
 \sum_{u,v\in B}\left(\sum_{z\in U} M_{zu}M_{zv}\right)^2
       \le \norm M_{\op}^2 |U| b=o(\ell^4).
\]
Thus all but $o(\ell^2)$ $2$-sets in $B_i$ pass the sign test in III
for $(1/2+o(1))|U|$ rows in $U$. Each missing incidence spoils
at most $b$ triples, hence $o(\ell^3)$ in total. The bound on
III implies $e(D[B_i])=o(\ell^2)$. Since $e(D)$ and
$|B_1||B_2|$ have the same leading term, $D$ contains all but
$o(\ell^2)$ edges of $C(B_1,B_2)$. This proves the claimed cut along every
convergent subsequence. Minimizing the number of disagreements
gives the $o(\ell^2)$ assertion for the whole sequence.
\end{proof}

If we delete $o(\ell^2)$ edges of $L$ and the remaining graph meets
the size hypothesis, the same cut works for both graphs. In particular
we may delete a matching.

Let $\cQ$ be any family of marked $2$-sets of maximum degree
$D_0=o(\ell)$. Use the subscript $0$ as in Section~\ref{counting}.
Suppose that for a fixed $0<\sigma<1/2$,
\begin{equation}\label{resass}
 \max_{p\notin\cQ}(X_p+P_p+N_p)=o(\ell^2),
 \qquad \lambda_p\ge\sigma\quad(p\notin\cQ\text{ internal}).
\end{equation}

\begin{lemma}\label{rectangles}
Under \eqref{resass} there is a collection $\cR$ of mixed triples,
each contained in a member of $\cP_0$, with the following properties.
Let $\cX_*$ consist of the members of $\cX_0$ containing a triple
in $\cR$. Then
\begin{align}
 P_0&\le N_0/2+(1-\sigma+o(1))\ell|\cR|+o(J_0),\label{pr}\\
 |\cX_*|&\ge(1-o(1))\ell|\cR|-o(J_0),
       \qquad \ell|\cR|=O(E_0).\label{xr}
\end{align}
\end{lemma}

\begin{proof}
Choose $\eta$ tending to zero so slowly that $\eta\ell\to\infty$
and the maximum in \eqref{resass} is at most $\eta^4\ell^2$.
A mixed triple $I$ is \emph{heavy} if
$h_I^0+\deg_{\cP_0\cup\cN_0}(I)\ge\eta\ell$.
There are $O(J_0/(\eta^2\ell))$ heavy triples. Indeed, if the
first term is at least $\eta\ell/2$, its contribution to $E_0$
is $\Omega(\eta^2\ell)$, and otherwise its rectangle degree is
at least $\eta\ell/2$. Each $2$-set belongs to $O(\eta^3\ell)$
heavy triples, by summing the degrees of the triples containing
it. Any two distinct triples in a $4$-set share a $2$-set. Thus
\begin{equation}\label{twotriples}
\#\{4\text{-sets containing at least two heavy triples}\}
       =O(\eta J_0)=o(J_0).
\end{equation}
This estimate includes both rectangles and ordinary $4$-sets.

Take $xyuv\in\cP_0$, $x,y\in A$, $u,v\in B$. Its sign product is
$+1$. For a fifth vertex we always exclude the four displayed
vertices and those forming a member of $\cQ$ with any of them,
discarding at most $4D_0+4$ choices.
\begin{enumerate}
\item For $w\in B$ with $M_{xw}M_{yw}=-M_{xu}M_{yu}$, the rectangles
$xyuw,xyvw$ are prescribed edges. At least one of them is in
$\cN_0$, or one of $xuvw,yuvw$ is in $\cX_0$.
\item For $z\in A$ with $M_{zu}M_{zv}=-M_{xu}M_{xv}$, the rectangles
$xzuv,yzuv$ are prescribed edges. At least one of them is in
$\cN_0$, or one of $xyzu,xyzv$ is in $\cX_0$.
\end{enumerate}
Each test has at least $(\sigma-o(1))\ell$ choices. Every error
it produces contains a triple of $xyuv$. A nonheavy triple accounts
for fewer than $\eta\ell$ choices in either test. Hence each added
rectangle has a heavy triple. Except for the $o(J_0)$ rectangles
in \eqref{twotriples} it has a unique one.

Write $V_I$ for the set of fourth vertices giving additions with
unique heavy triple $I$. Suppose $I=xyu$ and $v\in V_I$, the
other orientation being symmetric. In the first test the only
possible error through $I$ is $xyuw\in\cN_0$, and in the second
it is $xyzu\in\cX_0$. Consequently
\begin{equation}\label{twotests}
 N_{0,I}\ge(\sigma-o(1))\ell,\qquad h_I^0\ge(\sigma-o(1))\ell,
 \qquad |V_I|\le(1-\sigma+o(1))\ell .
\end{equation}
The last bound uses the size of the class containing $u$ when $B$
is partitioned according to the sign of $M_{xv}M_{yv}$ for $v\in B$.

Let $\cR=\{I:|V_I|\ge\sigma\ell/4\}$. For $I\notin\cR$ with
$V_I\ne\varnothing$ we have $|V_I|\le N_{0,I}/2$ by
\eqref{twotests}. Summing and using \eqref{twotriples} to bound
multiple uses of a lost rectangle proves \eqref{pr}.

We show that $h_I^0\ge(1-o(1))\ell$ for every $I\in\cR$.
Take $I=xyu$ and set $Z_I=\{z\in A\setminus\{x,y\}:xyzu\in H\}$.
For fixed $v\in V_I$ and $z\in Z_I$ with
$M_{zu}M_{zv}M_{xu}M_{xv}=-1$, the second test forces an error
on one of the three nonheavy triples unless the choice was
excluded. There are at most $3\eta\ell+4D_0+4$ such $z$ per $v$.
On $Z_I\times V_I$ the indicated sign matrix is obtained by
row and column changes of $M$. Its sum is $o(\ell^2)$ by
\eqref{basic}. Since it has $o(\ell^2)$ negative entries and
$|V_I|\ge\sigma\ell/4$, we get $|Z_I|=o(\ell)$ uniformly.
At most $3D_0$ completions of $I$ contain an excluded $2$-set, since
$I$ itself contains none. This proves the assertion. Each such
triple contributes $\Omega(\ell)$ to $E_0$. Applying
\eqref{twotriples} now to the holes proves \eqref{xr}.
\end{proof}

For this family of marks distribute the weights for $\cV=\cY_0$
on $\cU=\cX_0$ as in Section~\ref{weights}. We keep the weights
fixed when we pass to subfamilies.
Let $\mathcal W=\cX_0\setminus\cX_*$. For $xyu\in\cR$, $x,y\in A$,
the total weight received by holes through $xyu$ is at most $Y_{xy}$.
Indeed, each contributing pure edge contains $xy$ and sends at most
one unit for this choice of $u$. Since $xy$ is unmarked,
$Y_{xy}\le X_{xy}+O(\eps^2\ell^2)=o(\ell^2)$ by \eqref{q} and
\eqref{resass}. The same holds on the other side. By \eqref{xr},
$\sum_{D\in\cX_*}s(D)\ge|\cX_*|-o(J_0)$.
Thus \eqref{conservation}, \eqref{pr} and \eqref{xr} give
\begin{align}
 \Delta_0
 &\ge\sum_{D\in\mathcal W}s(D)+\frac{\sigma}2|\cX_*|
       +\frac12N_0-o(J_0)-\frac{W_A}b-\frac{W_B}a .\label{residue}
\end{align}
Moreover,
\begin{equation}\label{account}
             J_0=O\big(E(\mathcal W)+|\cX_*|+N_0\big).
\end{equation}
Indeed, adding one hole increases $E$ by $O(1)$, since it affects
just three mixed triples. Now use \eqref{pr} and \eqref{xr} to
bound $P_0$ and absorb $o(J_0)$ on the left.

For now we mark all exceptional $2$-sets and also those $2$-sets
for which $X_p+P_p+N_p$ is large. Thus we take $\sigma=1/8$ and
\[
 \cQ=\cM\cup\{p\in\tbinom{[n]}2:X_p+P_p+N_p\ge\eps^{1/4}\ell^2\}.
\]
Fix $\gamma$ as in Corollary~\ref{cost} and denote the error
term in \eqref{weightcost} by $A_d=\gamma\binom a2(d-2)_+^2$.
The following estimate retains a contribution from each marked
$2$-set for which $B_p>0$.

\begin{proposition}\label{compare}
There is an absolute constant $c>0$ such that
\begin{equation}\label{comparison1}
 e(G)-e(H)+A_d\ge cJ_0+\frac12\sum_{p\in\cQ}(B_p)_+-O(\eps S).
\end{equation}
Moreover, every $p\in\cQ\setminus\cM$ satisfies
$B_p\ge c\sqrt\eps\,\ell^2$.
\end{proposition}
\begin{proof}
For crossing $2$-sets use Lemma~\ref{cross}. For internal $2$-sets outside
$\cM$, \eqref{q} and \eqref{gain} give, for some $c_1>0$,
\[
 B_p\ge c_1\big(X_p^2/\ell^2+P_p+N_p\big)-O(\eps\ell^2).
\]
Indeed, we can retain a fixed fraction of $X_p-Y_p$ and of $P_p$
since $1-\lambda_p/2\le1-\sigma/2$. This proves the second assertion.
On $\cM$ the same two inequalities give $B_p\ge-O(\eps\ell^2)$.

The marked $2$-sets have maximum degree $D_0=O(\eps^{7/4}\ell)$.
For the second family in the definition of $\cQ$, sum $X_p+P_p+N_p$
over $2$-sets through a fixed vertex and use \eqref{accuracy}.
Each incident change contributes at most three. For $\cM$ use
$\sum_{y\ne x}c_{xy}^2\le b\norm M_{\op}^2$ and its transpose.
This proves \eqref{resass} with the required degree bound.
There are $O(|\cQ|D_0\ell)$ $4$-sets containing at least two marks.
Indeed, two intersecting marks occur together in at most $n-3$
such sets and two disjoint marks in just one. The bound follows
from $|\cQ|\le\ell D_0$. Hence
\[
 e(G)-e(H)=\Delta_0+\sum_{p\in\cQ}B_p
                                      +O(|\cQ|D_0\ell).
\]

If a pure edge $q\in\cY_0$ and an opposite vertex $u$ have no
hole in $\cX_0$ on $q\cup\{u\}$, then $xu\in\cQ$ for some $x\in q$
by $\K$-freeness. Each such mark allows at most $O(\eps^2\ell^3)$
choices by \eqref{accuracy} at $x$. Applying \eqref{weightcost} to
$\mathcal W$ in \eqref{residue} and using \eqref{account} gives
\[
 \Delta_0\ge c_2J_0-A_d-O(|\cQ|\eps^2\ell^2)
\]
for some $c_2>0$. The total error per mark is $O(\eps\ell^2)$,
including the possible negative part of $B_p$. Outside $\cM$ it is
absorbed by $B_p/2$. On $\cM$ the errors sum to $O(\eps S)$,
since each $c_p^2$ there is $\Omega(\ell^2)$.
\end{proof}

Since $a\sim\ell$ and $(d-2)_+^2\le d^2-d_0^2$,
$A_d\le(\gamma/2+o(1))(d^2-d_0^2)\ell^2$. By \eqref{balance},
$U_0(n)-U(a,b)\ge(1/16-o(1))(d^2-d_0^2)\ell^2$.
Combining these estimates with \eqref{gram} and
Proposition~\ref{compare} gives
\begin{equation}\label{global}
\begin{split}
 U_0(n)-e(H)
 &\ge\left(\frac1{16}-\frac\gamma2-o(1)\right)(d^2-d_0^2)\ell^2
        +\left(\frac18-o(1)\right)S\\
 &\qquad+cJ_0+\frac12\sum_{p\in\cQ}(B_p)_+ .
\end{split}
\end{equation}
The first coefficient is positive for $n\ge n_0$ since
$\gamma<1/8$. In particular, $e(H)\le U_0(n)$ for either choice
of $H$.

For the rest of the proof of Theorem~\ref{kalai}, let $H$ be a
maximum $\K$-free $4$-graph. By \eqref{global} and the definition
of $g(n)$, we have $0\le U_0(n)-e(H)\le U_0(n)-g(n)$.
If there is a Hadamard order in $[n/2,n/2+D]$, Lemma~\ref{lower}
and \eqref{Uexp} show that both $e(H)/\binom n4$ and $g(n)/\binom n4$
differ from $11/16+3/(4n)$ by $O((1+D)/n^2)$.
We use \eqref{smallinput} to show that no additional marks are needed.

\begin{lemma}\label{softglobal}
For every $n\ge n_0$,
\begin{equation}\label{softbound}
 d\le2,\quad \cQ=\cM,\quad 0\le e(H)-e(G)=o(\ell^2),\quad
 \max_{p\in\cQ}|B_p|=o(\ell^2).
\end{equation}
In particular, uniformly over $p\notin\cQ$,
\begin{equation}\label{offsmall}
                       X_p+P_p+N_p=o(\ell^2).
\end{equation}
\end{lemma}
\begin{proof}
By \eqref{global} and \eqref{smallinput},
\begin{equation}\label{smallscale}
 d\le\ell^{o(1)},\qquad S+J_0+\sum_{p\in\cQ}(B_p)_+
                                       \le\ell^{2+o(1)}.
\end{equation}
In particular $\norm M_{\op}^2\le b+\sqrt{2S_A}\le\ell^{1+o(1)}$.
There are at most $\ell^{o(1)}$ $2$-sets in $\cM$, and at most
$\ell^{o(1)}/\sqrt\eps\le\ell^{1/4+o(1)}$ other marked $2$-sets
by Proposition~\ref{compare} and \eqref{accuracy}. All $4$-sets
containing a mark together number at most $\ell^{9/4+o(1)}$.

For $v$ fixed, $\sum_{I\ni v}(h_I^0)^2=O(\ell E_0+\ell^2)$,
where the sum is over mixed triples. Every hole through $v$
contains such a triple, so by Cauchy's inequality the number
through $v$ is at most $\ell^{5/2+o(1)}$, including holes with
marks. Applying the same argument to all mixed triples gives
$X\le\ell^{3+o(1)}$. For each pure edge through $v$ and each
opposite vertex, choose a hole in their union. A hole through
$v$ occurs $O(\ell)$ times. One avoiding $v$ determines the
pure edge and the opposite vertex. Dividing by the opposite size
bounds the pure degree by $\ell^{5/2+o(1)}$. Since $P_0+N_0\le J_0$,
we conclude
\begin{equation}\label{rate}
 \max_v\deg_{H\sym G}(v)\le\ell^{5/2+o(1)},\qquad
 \eps\le\ell^{-1/4+o(1)} .
\end{equation}
Thus \eqref{comparison1} gives
\[
 e(H)-e(G)+cJ_0+\frac12\sum_{p\in\cQ}(B_p)_+
                          \le A_d+O(\eps S)=A_d+o(\ell^2).
\]

If $d\ge3$, move $k=\floor{d/2}$ vertices successively from
the larger part to the smaller one. At a step with sizes $a',b'$
delete one row and adjoin an independent uniform sign column.
The expected change in the rectangle count is at least
$\tfrac14(a'-1)b'(a'-b'-2)$,
since the deleted row together with each of the other $a'-1$ rows
contributes at most $(b')^2/4$ rectangles, and each new rectangle
is present with probability $1/2$.
For the ordinary edges the total change is $o(\ell^2)$.
Indeed, their number is $ab(n^2-2ab-3n+4)/6$ and $ab$ increases
by $O(d^2)$, giving a change of $O(d^2(\ell+d^2))$ by \eqref{smallscale}.
The factors $a'-b'-2$ sum to $k(d-k-1)\ge(d-2)^2/4$. Thus some
Giraud graph improves on $G$ by at least $(1/16-o(1))(d-2)^2\ell^2$,
greater than $A_d+o(\ell^2)$ since $1/16>\gamma/2$. This contradicts
extremality.

Hence $d\le2$ and $A_d=0$. Since
$\eps S=o(\sqrt\eps\,\ell^2)$ by \eqref{smallscale} and \eqref{rate},
the second assertion of Proposition~\ref{compare} excludes every
mark outside $\cM$. The remaining assertions follow from the last
comparison, $B_p\ge-O(\eps\ell^2)$ and the definition of the marks.
\end{proof}

\begin{proof}[Proof of Proposition~\ref{matching}]
By \eqref{softbound}, $\cQ=\cM$, $d\le2$ and
$e(H)-e(G)=o(\ell^2)$. For $p\notin\cM$, \eqref{offsmall}
bounds $X_p+P_p+N_p$. If $p$ is crossing then $Y_p=0$, and
otherwise \eqref{q} gives $Y_p\le X_p+O(\eps^2\ell^2)$.
Thus $\deg_{H\sym G}(p)=o(\ell^2)$ uniformly for $p\notin\cM$.
Every $p\in\cM$ contributes
$c_p^2>(3r_p/4)^2$ to $S$, so \eqref{smallscale} gives
$T\le\ell^{o(1)}$.
Replacing any row $x$ by independent uniform signs changes the
expected edge count by
$\tfrac14\bigl(\sum_{z\ne x}c_{xz}^2-(a-1)b\bigr)$.
This is at most $e(H)-e(G)=o(\ell^2)$ by extremality. Hence
$\sum_{z\ne x} c_{xz}^2\le (1+o(1))b^2$. Since
$2(3/4)^2>1$, $\cM$ is a matching. If $|c_{xy}|/b\to1$, then
$|c_{xz}|,|c_{yz}|=o(\ell)$ uniformly for $z\notin\{x,y\}$.
The same statements hold for columns.
If $a-b=2$ there is no member of $\cM$ in the larger part.
Indeed, the first balancing move in the preceding proof, removing
an endpoint of such a member $xy$, saves an additional $c_{xy}^2/4$,
contradicting \eqref{softbound}.
It follows that $1\le g_p\le4$ for every $p\in\cM$, since
$g_p=2-d$ in the larger part and $g_p=2+d$ in the smaller one.
\end{proof}

\section{Proof of Proposition~\ref{outside}}\label{sharing}

By Proposition~\ref{matching} and Lemma~\ref{softglobal}, we may
take $\cQ=\cM$ in the estimates of Section~\ref{twosets}.
We continue to use the subscript $0$ for families avoiding $\cM$.

For $p=xy\in\cM$, use the local notation of Section~\ref{counting}.
In studying $b_p$ we must exclude all other members of $\cM$
from the link. Put $L=L_H(p)\setminus(R\cup\cM)$ and
$R_p=R\setminus\cM$.
Since $Z\times B$ contains no member of $\cM$ and the two portions
of the link are disjoint, we obtain
\begin{equation}\label{uniquelink}
 b_p=e(L)-|Z|b-|R_p\setminus L_H(p)|.
\end{equation}
Uniformly for $p\in\cM$, $b_p=o(\ell^2)$. Indeed $b_p=-B_p+O(T)$ and \eqref{softbound} applies. Hence
$e(L)\ge|Z|b-o(\ell^2)$, so the cut conclusion of Lemma~\ref{inside}
applies after these deletions. For any vertex $w$ in a tested
triangle, the witness contains $xw$ or $yw$. Both $2$-sets are unmarked by
the matching property. Hence \eqref{offsmall}
gives $o(\ell^2)$ tested triangles at $w$. The witness contains
only one of $x,y$ and no other member of the matching, since each of the
three triangle edges avoids $\cM$. Finally, if $r>0$ in Lemma~\ref{inside}, then
$\lambda_p=o(1)$ and hence $|c_{xy}|/b\to1$. The row estimate
in the proof of Proposition~\ref{matching} gives
$|c_{xz}|=o(\ell)$ uniformly for $z\in Z$.

A hole avoiding the matching may occur in the tests for several members of the matching.
We first bound the amount of weight that can be assigned to each of them.

For $p=xy\in\cM$ let $\Gamma_p$ be a graph on $Z$ avoiding all
members of $\cM$, with maximum degree $o(\ell)$ uniformly in $p$.
For a pure triple $I$ avoiding the matching let $n_I$ be the
number of holes in $\cX_0$ containing $I$, and put $r_I=|I\cap\bigcup_{p\in\cM}p|$. Define
\begin{equation}\label{shares}
 \omega(I)=\min\left\{1,\frac{n_I}{1+r_I}\right\},\qquad
 w_p(zz')=\sum_{i\in p}\omega(izz'),\qquad
 D_p=\sum_{zz'\in\Gamma_p}w_p(zz').
\end{equation}
The same triple $I$ occurs at most $r_I$ times, since each of
its matched vertices determines the member $p$ of $\cM$ and the other two vertices. If the weight is
distributed equally over its $n_I$ holes when $n_I>0$, each hole receives at most
$r_I/(1+r_I)\le3/4$. When $|\cM|=1$, every
triple in the sum has $r_I=1$.

\begin{lemma}\label{pay}
There exists an absolute constant $c>0$ such that, for all but
finitely many terms of the sequence,
\begin{equation}\label{payformula}
 \Delta_0\ \ge\ (1+c)\sum_{p\in\cM}D_p+cJ_0 .
\end{equation}
\end{lemma}
\begin{proof}
Apply the weighting of Section~\ref{weights} with
$\cU=\cX_0$ and $\cV=\cY_0$.
Every pure edge avoiding the matching, together with an opposite
vertex, contains a hole of $\cX_0$ since all marks are internal.
Thus $W_A=W_B=0$.

For $D=Iu\in\cX_0$, $I\in\binom A3$, let $w(D)$ be the total
share assigned to $D$ in \eqref{shares}. We claim that
\begin{equation}\label{onehole}
                      s(D)\ge \tfrac76 w(D).
\end{equation}
Indeed, $w(D)\le\min\{3/4,r_I/n_I\}$. None of the $r_I$ partners
can extend $I$ to a member of $\cY_0$. By $|a-b|\le2$,
$s(D)\ge1-(a-3-r_I)/b\ge(1+r_I)/b$.
This suffices if $n_I\ge7b/8$, since $r_I\le3$.

If $n_I<7b/8$, more than $b/8$ vertices $v\in B$ satisfy $Iv\in H$.
For each such $v$ and each $Iz\in\cY_0$, some $ijzv$ with
$ij\in\binom I2$ is a hole. It determines $z,v$. By \eqref{offsmall}
the three $2$-sets of $I$ lie in only $o(\ell^2)$ holes in total.
Thus $I$ has $o(\ell)$ extensions in $\cY_0$, giving
$s(D)=1-o(1)$ and proving \eqref{onehole}. The other side is identical.

It remains to exclude the holes already used for rectangles.
For $iju\in\cR$, $i,j\in A$, a completion $ijzu$ of positive
share either has $z$ matched, or has $i$ or $j$ matched and $z$
adjacent to the other vertex in the corresponding $\Gamma_p$.
There are at most $2T+2\max_p\Delta(\Gamma_p)=o(\ell)$ choices.
Thus $\sum_{D\in\cX_*}w(D)=o(J_0)$ by \eqref{xr}. Since each hole
has a unique pure triple, \eqref{onehole} gives
\[
 \sum_{D\in\mathcal W}s(D)\ge\tfrac76\sum_{p\in\cM}D_p-o(J_0).
\]
Give this bound weight $9/10$ and \eqref{weightcost} weight $1/10$.
Now $A_d=0$ and $(9/10)(7/6)>1$, so \eqref{residue} and
\eqref{account} give \eqref{payformula}.
\end{proof}

Fix $p=xy\in\cM$. Recall that $L$ is the link in \eqref{uniquelink}
and $g_p=b-|Z|$. We shall find a cut $C_p$ on the vertices left
after discarding $h$ vertices of low degree and setting aside a
further $s$ vertices of $Z$. Write its sides as $Z_1\cup B_1$ and
$Z_2\cup B_2$, and put
\[
 k=|Z_2|,\qquad t=|B_1|,\qquad
 a_p=|C_p\cap\cM|,\quad u_p=|C_p\cap R_p|,\quad v_p=|R_p\setminus L_H(p)|.
\]
Take $\Gamma_p=L[Z_1]\cup L[Z_2]$ in \eqref{shares}. We count
the edges within $Z_2$ separately since $B_1$ can be small.
For $u\in B_1$ let $m_u$ count its nonneighbors in $Z_2$ and put
\begin{equation}\label{unpaid}
 \delta_p=\sum_{zz'\in L[Z_2]}(1-w_p(zz'))-\sum_{u\in B_1}m_u .
\end{equation}

\begin{lemma}\label{refine}
We can make these choices simultaneously with
$\max_p\Delta(\Gamma_p)=o(\ell)$ so that
\begin{equation}\label{savedlink}
 b_p+a_p+u_p+v_p+\tfrac12 h\ell^{9/10}
 \le D_p+\frac{J_0}{\sqrt\ell}+
 \begin{cases}
 (t-k)(g_p+k-t)+\delta_p & \text{if }s=0,\\[2pt]
 g_p^2/4-s(g_p+1)/2-s^2/4 & \text{if }s>0 .
 \end{cases}
\end{equation}
We have $|B_2|\ge b/3$, and $t\ge\ell^{4/5}$ whenever $s>0$.
The number of edges of $L$ within the sides of $C_p$ outside
$L[Z_2]$ is at most $D_p+J_0/\sqrt\ell$.
\end{lemma}

\begin{proof}
Take any sequence of members of $\cM$ and pass to a subsequence
as in Lemma~\ref{inside}. We give the construction on this subsequence.

\medskip
\noindent\textit{Claim 1.}
After discarding $h$ vertices of degree below $(1-\delta)\ell$
and setting aside $s$ further vertices of $Z$, each remaining
vertex has $o(\ell)$ neighbors on its own side and $o(\ell)$
nonneighbors on the other side. Here $\delta\to0$,
$\delta\ge\ell^{-1/10}$, both sides have size
$\ell+o(\delta\ell)$, and $s=0$ if $r=0$.

\smallskip
Choose $\delta$ decreasing so slowly that the two sides of the cut in
Lemma~\ref{inside} have size $\ell+o(\delta\ell)$ and its error is
$o(\delta^2\ell^2)$. Discard all vertices below the degree threshold
simultaneously. Each accounts for at least $\delta\ell/2$ missing
crossing incidences, so $h=o(\delta\ell)$. All other degrees are
at least $\ell-o(\ell)$ in the remaining graph.
For a sequence of remaining vertices, pass to a subsequence along
which the number of neighbors in each of $Z_1,Z_2,B_1,B_2$, divided
by $\ell$, has a limit. Say that a class occurs if its limit is positive.

For $z\in Z$, the classes $Z_i,B_j$ with $i\ne j$ cannot both occur
by I and the cut approximation, since there are $o(\ell^2)$ tested
triangles at $z$. If both parts occur, the neighborhood therefore
agrees with one side up to $o(\ell)$ vertices. If only $B$ occurs and
$r>0$, almost all of $B$ is present. Each sign of $M_{xu}M_{zu}$
occurs for $b/2+o(\ell)$ vertices $u\in B$ since $|c_{xz}|=o(\ell)$.
As $B_1,B_2$ both have linear size, $\Omega(\ell^2)$ edges of
$C(B_1,B_2)$ have endpoints of opposite signs, contradicting III.
Indeed, let $p_i$ be the limiting fraction of vertices $u\in B_i$
with $M_{xu}M_{zu}=1$, passing to a subsequence if necessary.
Then $p_1(1-p_2)+p_2(1-p_1)=0$ only if $p_1=p_2=0$ or
$p_1=p_2=1$, both impossible since each sign occurs on
$b/2+o(\ell)$ vertices. If only $Z$ occurs and
$r>0$, the neighborhood is nearly all of $Z$. For $r=0$ either single part already agrees
with one side up to $o(\ell)$ vertices.

For $u\in B$, the two $Z$ classes cannot both occur by I, nor
can both $B$ classes by II. If $Z_i,B_j$ occur with $i\ne j$, the
matrix on these two neighbor sets with entries
$M_{zu}M_{zv}M_{xu}M_{xv}$ is a submatrix of $M$ with row and column
sign changes. Half its entries up to $o(\ell^2)$ are negative,
and only $o(\ell^2)$ entries correspond to missing edges of the cut.
This contradicts III. Again the neighborhood is nearly one side.
Choose a nearest allowed neighborhood for each vertex, putting it
on the side opposite to that neighborhood. When $r>0$, set aside
those vertices of $Z$ for which the choice is $Z$ itself.
The preceding argument gives a uniform $o(\ell)$ error. A change of
side or setting a vertex aside costs $\Omega(\ell)$ discrepancies
with the original cut, since the last option occurs only for $r>0$.
Hence only $o(\delta^2\ell)$ vertices change sides or are set
aside. This proves the claim and gives $\Delta(\Gamma_p)=o(\ell)$,
$|B_2|\ge b/3$ and $t\ge\ell^{4/5}$ if $s>0$.

\medskip
\noindent\textit{Claim 2.}
The number of edges inside the two sides, together with edges from
the $s$ vertices to the remaining vertices of $B$, is at most
\[
 D_p+\frac{J_0}{\sqrt\ell}+
 \begin{cases}
 \displaystyle\sum_{zz'\in L[Z_2]}(1-w_p(zz'))&\text{if }s=0,\\
 0&\text{if }s>0 .
 \end{cases}
\]

\smallskip
Each internal $BB$ edge has $\Omega(\ell)$ common neighbors in
opposite $B$ if that class is linear, giving tests of type II.
Otherwise almost all of $Z$ is opposite, giving $\Omega(\ell)$
tests of III since $uv\in L[B]$ implies $|c_{uv}|\le3a/4$.
Similarly, an internal $ZB$ edge gives $\Omega(\ell)$ tests of I
if opposite $Z$ is linear, and of III otherwise, using $|c_{xz}|\le3b/4$.
An edge from a vertex set aside to core $B$ gives $\Omega(\ell)$
tests of I since then $r>0$.

Every triangle of type III has a witness in $\cN_0$, and
that rectangle determines the triangle for this $p$. Thus edges counted this way number $O(N_0/\ell)$. For I or II
one of the mixed triples obtained by adjoining $x$ or $y$ to the
edge has $\Omega(\ell)$ completions in $\cX_0$. It determines the
edge and contributes $\Omega(\ell)$ to $E_0$. Here we use that the
witnesses avoid the matching, as observed after \eqref{uniquelink}.
Together these edges number at most $J_0/\sqrt\ell$ for all but
finitely many terms of the subsequence.

Each $zz'\in L[Z_1]$ has $\Omega(\ell)$ common neighbors in $B_2$.
By I, $n_{xzz'}+n_{yzz'}=\Omega(\ell)$, so $w_p(zz')\ge1$.
When $s>0$ we have $r>0$ and the same argument applies to $L[Z_2]$
using $B_1$. This proves Claim 2 and the asserted bound outside
$L[Z_2]$.

\medskip
\noindent\textit{Counting the cut.}
Among the edges of the cut missing from $L$, those counted by
$a_p,u_p,\sum_{u\in B_1}m_u$ are disjoint. They belong to $\cM$,
to $R_p$, and to $Z_2\times B_1$, respectively.

Put the $h$ discarded vertices back into the cut, placing vertices
of $Z$ on the first side and vertices of $B$ on the second.
By Claim 1 this adds at least $(1-\delta/2)\ell$ edges to the cut
per vertex, counting only edges to vertices of the original cut.
The degrees of the discarded vertices in $L$ are less than
$(1-\delta)\ell$. Thus using
the enlarged cut as an upper bound saves at least $h\ell^{9/10}/2$.

If $s=0$, the enlarged cut has size
$(|Z|-k+t)(b+k-t)=|Z|b+(t-k)(g_p+k-t)$.
Using Claim 2, the three disjoint families of missing edges and
\eqref{uniquelink} gives the first bound in \eqref{savedlink}.

If $s>0$, the enlarged cut has size at most $(|Z|+b-s)^2/4$.
At most $s|Z|-\binom{s+1}2$ further edges join the vertices set
aside to $Z$, including edges among the vertices set aside. Since
\[
 \frac{(|Z|+b-s)^2}4+s|Z|-\binom{s+1}2-|Z|b
       =\frac{g_p^2}4-\frac{s(g_p+1)}2-\frac{s^2}4,
\]
Claim 2 gives the second bound. This count only uses $a_p,u_p$
among the missing edges.

Finally, for each $p$ minimize $\Delta(\Gamma_p)$ over the choices
satisfying the other conclusions, with value $+\infty$ if there is
none. If the minima divided by $\ell$ did not tend uniformly to zero,
a sequence of members of $\cM$ violating the conclusion would contradict the subsequence
construction above.
\end{proof}

For $t\ge4$, or $t\ge2$ when $\cM=\{p\}$, we have
\begin{equation}\label{average}
 \delta_p\le\frac1t\sum_{u\in B_1}
       \left((k-t)m_u-\binom{m_u+1}2\right)\le\frac{(k-t)_+^2}2 .
\end{equation}
Indeed, an edge $zz'\in L[Z_2]$ with $q$ common neighbors in
$B_1$ satisfies $w_p(zz')\ge\min\{1,q/4\}$ by I and \eqref{shares}.
For $|\cM|=1$ the denominator is two. Thus in either case
$1-w_p(zz')\le(t-q)/t$, where $t-q$ counts the vertices in $B_1$
that miss at least one of $z,z'$. At $u\in B_1$ at most
$\binom k2-\binom{k-m_u}2$ edges meet its nonneighbors.
Averaging and subtracting $\sum_{u\in B_1}m_u$
in \eqref{unpaid} proves \eqref{average}.

\begin{corollary}\label{linkcost}
For the choices in Lemma~\ref{refine},
\begin{equation}\label{tiny}
 e(H)-e(G)+J_0+\sum_p(D_p+a_p+u_p+v_p)=O(T^2).
\end{equation}
For every $p\in\cM$, $h=0$ and $B_1$ lies in the larger sign
class of $p$. If $m_p>0$, then $s=0$ and
\begin{equation}\label{tinyk}
 k+t=O(T^2),\qquad tm_p=O(T^2),\qquad |C_p\setminus L|=O(T^4).
\end{equation}
\end{corollary}
\begin{proof}
The second case in \eqref{savedlink} contributes at most $4$
beyond the common terms. For $s=0$ the contribution is at most $O(1)-(k-t)^2/4$, using $1\le g_p\le4$,
\eqref{average} for $t\ge4$ and $\delta_p\le\binom k2$ for $t\le3$.
Sum over $p$ and use \eqref{bookkeeping} and \eqref{payformula}.
Since $W_2\le\binom{|\cM|}2$ and $T/\sqrt\ell=o(1)$,
we obtain
\[
 e(H)-e(G)+\frac c2\Big(J_0+\sum_pD_p\Big)
       +\sum_p\left(a_p+u_p+v_p+\tfrac12h\ell^{9/10}\right)=O(T^2).
\]
All terms are nonnegative, so $h=0$ as $T^2\le\ell^{o(1)}$.
Also $|k-t|=O(T)$ whenever $s=0$, by retaining the square above.

Now all of $B$ survives. A minority vertex in $B_1$ would have
at least $b/3-m_p-1$ majority vertices in $B_2$ that are not matched to it, contradicting $u_p=O(T^2)$. Hence $tm_p\le u_p+T$.
If $m_p>0$, then $t=O(T^2)$ excludes $s>0$, so $k=O(T^2)$ as well.
By \eqref{bookkeeping}, \eqref{payformula} and \eqref{savedlink}
on the other members of $\cM$, $b_p\ge-O(T^2)$. The cut size differs from
$|Z|b$ by $O(T^2)$ and there are at most $D_p+J_0/\sqrt\ell+\binom k2
=O(T^4)$ internal edges. Now use \eqref{uniquelink}.
\end{proof}

\begin{proof}[Proof of Proposition~\ref{outside}]
Corollary~\ref{linkcost} gives $e(H)-e(G)=O(T^2)$, since each
term on the left of \eqref{tiny} is nonnegative. Taking all
$\Gamma_p$ empty in Lemma~\ref{pay} gives $\Delta_0\ge cJ_0\ge0$.

Suppose $\Delta_0=0$. Then $J_0=0$, so $P_0=N_0=0$ and
$X_0=Y_0$. Apply \eqref{conservation} with $\cU=\cX_0$ and
$\cV=\cY_0$. For every pure edge avoiding $\cM$ and every
opposite vertex, their union contains a hole since $H$ is
$\K$-free. The hole avoids $\cM$ because all members of $\cM$ are
internal. Thus $W_A=W_B=0$. As $d\le2$, \eqref{function} gives
$s(D)>0$ for every $D\in\cX_0$. Since the sum of these terms is
$X_0-Y_0=0$, we have $X_0=Y_0=0$ and hence $H_0=G_0$.
The converse follows from the definition of $\Delta_0$.
\end{proof}

\section{Proof of Lemma~\ref{variations}}\label{finalproof}

\begin{proof}
Every Giraud graph $G'$ satisfies
$e(G')-e(G)\le e(H)-e(G)=O(T^2)$
by Proposition~\ref{outside}. In particular, at fixed dimensions we can decrease
$S_A$ by at most $O(T^2)$ by \eqref{gram}.
For the first two assertions, take $p=xy\in\cM$ and use the
local notation with $p\subseteq A$. Delete row $x$ to obtain $V$.
By Section~\ref{notation}, the contribution to $S_A$ of a
replacement row $w^{\mathsf T}$ is $\|Vw\|^2$, with uniform
mean $(a-1)b$.

If $m_p=0$ the old row contributes at least $b^2$.
Thus the possible decrease in $S_A$ is at least
$b^2-(a-1)b=(g_p-1)b$. Since $T^2=o(b)$ and $g_p\ge1$, we have
$g_p=1$, and $V$ is square of
order $b$. Taking a least right singular vector in
\eqref{signvariance} gives $\lambda_{\min}(V^{\mathsf T}V)\ge
b-O(T^2)$, since the old contribution is at least $b^2$. This holds for $VV^{\mathsf T}$ as well. Testing on
$(e_i\pm e_j)/\sqrt2$ and using the diagonal $b$ bounds every
off-diagonal entry of both matrices by $O(T^2)$ in absolute
value. Restoring the copy up to sign adds $1$ or $-1$ to each
column product and repeats the row products up to sign.
Thus every product except that of $p$ is $o(\ell)$, proving
$\cM=\{p\}$.

Next suppose $g_p\ge3$ and $m_p=1$. Change a row sign if necessary
so $x,y$ differ in one coordinate. For every other row $z$ we have
$|c_{xz}-c_{yz}|=2$, so $c_{xz}^2+c_{yz}^2\ge2$.
One of $x,y$ therefore contributes at least $(b-2)^2+(a-2)$.
Delete that row. Since $a\le b-1$, the remaining $V$ has a unit
null vector $v$. By \eqref{signvariance} the saving is at least
$(b-2)^2+(a-2)-(a-1)(b-2)\ge a-2$,
a contradiction.

For the third assertion, suppose that $p\subseteq A$ and
$q\subseteq B$ belong to $\cM$ and $\max\{m_p,m_q\}\le\ell^{1/4}$.
Remove a row indexed by a vertex of $p$ and a column indexed by a
vertex of $q$. Write the matrix before removal in block form
\[
 \begin{pmatrix}V&v\\ w^{\mathsf T}&\epsilon\end{pmatrix},
 \qquad V\in\{\pm1\}^{(a-1)\times(b-1)}.
\]
Apart from terms fixed by $V$ and the dimensions, $S_A$ is
\begin{equation}\label{jointvariation}
           \|V^{\mathsf T}v\|^2+\|Vw\|^2+2\epsilon v^{\mathsf T}Vw .
\end{equation}
Indeed, expanding the old row products after adjoining $v$ gives
the first term up to a constant, and the last row contributes
$\|Vw+\epsilon v\|^2$. The partners of the removed column and row
give a coordinate of magnitude at least $\ell-O(\ell^{1/4})$ in
each of $V^{\mathsf T}v$ and $Vw$. Completing the square in the
first term replaces it by $\|V^{\mathsf T}v+\epsilon w\|^2-\|w\|^2$
and absorbs the last term. Thus the old value is at least
$2\ell^2-O(\ell^{5/4})$.

Choose a centered Gaussian vector with covariance
\[
 \begin{pmatrix}I&-V/\norm V_{\op}\\
 -V^{\mathsf T}/\norm V_{\op}& I\end{pmatrix}.
\]
This matrix is positive semidefinite by the definition of the norm.
Use the signs in the two blocks as $v,w$, and set $\epsilon=1$.
Each block separately consists of independent uniform signs, so
both expected squared norms in \eqref{jointvariation} equal $\|V\|_F^2$.
For standard normals of correlation $\rho$, the expected sign
product is $2\arcsin(\rho)/\pi$, since their projecting directions
make angle $\arccos\rho$ in a rotationally symmetric plane.
Consequently the expected value of \eqref{jointvariation} is
\[
  2\|V\|_F^2\left(1-\frac2\pi\arcsin\frac1{\norm V_{\op}}\right)
       \le 2\ell^2-\ell^{3/2-o(1)}
\]
since $\norm V_{\op}\le\norm M_{\op}\le\ell^{1/2+o(1)}$
by \eqref{smallscale} and Section~\ref{notation}. Some choice
therefore decreases $S_A$ by at least $\ell^{3/2-o(1)}$,
contradicting the $O(T^2)$ bound.
\end{proof}

\section{Proof of Proposition~\ref{linkfinal}}\label{linkproof}

\begin{proof}[Proof of Proposition~\ref{linkfinal}(1)]
Since $m_p=0$, we have $R=\varnothing$. As $\cM=\{p\}$,
$L=L_H(p)$ and $a_p=u_p=v_p=0$.
In \eqref{savedlink} the second alternative is strictly negative
for $s>0$. For $s=0$ and $t\ge2$, \eqref{average} gives
\[
 (t-k)(1+k-t)+\delta_p
 \le (t-k)(1+k-t)+(k-t)_+^2/2\le0,
\]
with equality possible only for $k=t$ or $k=t-1$. For $t\le1$
use $\delta_p\le\binom k2$. The result is again nonpositive and
strictly negative for $k\ge2$. Thus $b_p\le D_p+J_0/\sqrt\ell$.
By \eqref{payformula} and \eqref{bookkeeping},
\[
 0\le e(H)-e(G)\le J_0/\sqrt\ell-c(D_p+J_0).
\]
It follows that $D_p=J_0=0$, $s=0$ and $e(H)=e(G)$.
Since $b_p\le0$ and $W_2=0$, Proposition~\ref{outside} and
\eqref{bookkeeping} give $b_p=\Delta_0=0$.

Lemma~\ref{refine} rules out every internal edge outside $L[Z_2]$.
If $t\ge2$, equality in \eqref{average} with $k\le t$ forces every
$m_u=0$. Thus every edge of $L[Z_2]$ would have weight at least
one, contrary to $D_p=0$. If $t\le1$, then $k\le1$.
Thus no edge of $L_H(p)$ lies within either side of $C_p$.
\end{proof}

For the second assertion, suppose that $m_p>0$ for all $p\in\cM$.
By Corollary~\ref{linkcost} we have $h=s=0$ and $k,t=O(T^2)$ at
each $p\in\cM$. Write $K_p=Z_2$ and $U_p=B_1$. Thus $C_p$ is
obtained from $C(Z,B)$ by moving the $k$ vertices of $K_p$ and
the $t$ vertices of $U_p$ to the opposite sides. We say that
$C_p$ \emph{separates} $q\in\cM\setminus\{p\}$ if the endpoints
of $q$ lie on different sides of $C_p$. There are $a_p$ such
members $q$ of $\cM$.
Put $h_p=|\cM\cap\binom{K_p}2|$.

\begin{lemma}\label{collisions}
For the contribution of $4$-sets containing two members of $\cM$
in \eqref{bookkeeping}, we have
\begin{equation}\label{collisionsum}
 W_2-\sum_p(a_p+u_p+v_p)
 \ \le\ \sum_p \big(h_p-2|U_p|m_p\big).
\end{equation}
If $K_p=U_p=\varnothing$ for every $p\in\cM$, then
$p\cup q\in H$ implies $p\cup q\in G$ for all distinct
$p,q\in\cM$.
\end{lemma}
\begin{proof}
First take distinct $p,q\in\cM$ in the same part. Their union
is absent from $G$. If $C_p$ separates $q$ or $C_q$ separates $p$,
count a possible gain against one corresponding unit of $a_p$ or
$a_q$. Otherwise both endpoints of $q$ lie in $K_p$ or neither
does, and similarly in reverse. If neither moves in
either direction, choose an opposite vertex adjacent to both
endpoints in each of the two links. All but $O(T^4+T^2)$ choices
work by \eqref{tinyk}. Together with the union, these four edges
would form $\K$. Thus each remaining gain can be assigned to a
member $p$ of $\cM$ for which $q\subseteq K_p$. Make just one
such assignment for each gain. There are at most $h_p$ assignments to $p$.

Now take $p=xy\subset A$, $q=uv\subset B$.
If $G(p\cup q)=0$, both $u,v$ have the same product sign for
$p$, and both $x,y$ have the same product sign for $q$.
Again, if $C_p$ separates $q$ or $C_q$ separates $p$, count
a possible gain against $a_p$ or $a_q$ as above. Suppose neither
separation occurs. If both $u,v$ move, then $m_p=O(T^2)$ by \eqref{tinyk}
and $m_q>\ell^{1/4}$ by Lemma~\ref{variations}, so $U_q$ is
empty. For all but $O(T^4+T^2)$ vertices $w\in B\setminus\{u,v\}$,
the $2$-sets $uw,vw$ cross $C_p$ and are present in $L$ at $p$.
At $q$, $x,y$ are unmoved and $w\notin K_q$ except for $O(T^2)$
choices. Thus $xw,yw$ are present in the link of $q$ outside
another $O(T^4+T^2)$ exceptions. Such a $w$ rules out the union.
The same argument applies if both $x,y$ move.

There remains the case where none of the four vertices moves in
the other cut. Choose the orientation with $m_q>\ell^{1/4}$.
At least $m_q$ rows $z$ have product sign for $q$ opposite to
that of $x,y$. For these rows $xz,yz$ are prescribed in the
link of $q$. All but $O(T^2+T)$ of them have both edges present,
by the bound on $v_q$ and the matching exclusions. For all but
$O(T^4+T^2)$ rows, $z\notin K_p$ and both $zu,zv$ are present in
the link of $p$ by \eqref{tinyk}. Since $T^4=o(\ell^{1/4})$,
a common choice exists and excludes the proposed gain.
In particular, if no vertices move in any cut, the preceding two
cases exclude every gain on the union of two members of $\cM$.

It remains to count the losses from $R$. For $t=|U_p|>0$
there are $tm_p$ $2$-sets $uv$ with $u\in U_p$ and $v$ in the
minority sign class. Every such $2$-set crosses $C_p$ and belongs
to $R$. We claim that $xyuv\notin H$. Indeed for all but
$O(T^4+T^2)$ vertices $w$ of $B$ we have $xyuw,xyvw\in H$.
For the first edge use the cut and \eqref{tinyk}, for the second
use $R_p$ and $v_p$, omitting moved and minority vertices.
Here $m_p=O(T^2)$. If $uv$ is not matched, a present $xyuv$
would force a hole $xuvw$ or $yuvw$ for every such $w$. Except
for mates of $u,v$, these avoid $\cM$. Hence $h^0_{xuv}+h^0_{yuv}$
is at least $(1-o(1))\ell$, whereas \eqref{energy} and \eqref{tiny}
give $\max_{I} h_{I}^0=O(1+\sqrt{\ell J_0})\le\ell^{1/2+o(1)}$.
If $uv=q$ is matched, $U_q=\varnothing$ as above, and for almost
every $w$, $xuvw,yuvw$ are present by \eqref{tinyk} at $q$.
This also gives a contradiction.

An unmatched $uv$ in this count contributes one unit to $u_p$
because $uv\in C_p\cap R_p$ and a further unit to $v_p$ because
an edge of $G$ is lost. A matched $uv=q$ contributes one unit to
$a_p$ and a negative unit to $W_2$, since $G(p\cup q)=1$. It cannot
occur in the reverse count because $U_q=\varnothing$. None of
these contributions to $a_p$ was counted for a gain, since gains
require $G(p\cup q)=0$. This proves \eqref{collisionsum}.
\end{proof}

\begin{proof}[Proof of Proposition~\ref{linkfinal}(2)]
In each summand below, $k=|K_p|$ and $t=|U_p|$ refer to the
cut at $p$. By \eqref{savedlink} and \eqref{collisionsum},
\begin{align*}
 \sum_{p\in\cM}b_p+W_2
 &\le \sum_{p\in\cM}D_p+\frac{|\cM|}{\sqrt\ell}J_0\\
 &\quad+\sum_{p\in\cM}\big((t-k)(g_p+k-t)-2m_pt+\delta_p+h_p\big).
\end{align*}
By \eqref{payformula}, $\Delta_0\ge(1+c)\sum_pD_p+cJ_0$.
Since $|\cM|/\sqrt\ell=o(1)$, the first line on the right is
at most $\Delta_0/(1+c)$ for $n\ge n_0$. We show that every
summand in the second line is nonpositive, with equality only
if $k=t=0$.

By Lemma~\ref{variations}, $g_p\le2m_p$. Hence the first two
terms in the summand total at most $-k-(k-t)^2$. If $t\ge4$,
use \eqref{average} and $h_p\le k/2$ to obtain the strict bound
$-k/2-(k-t)^2/2<0$.

For $t\le3$ we have $\delta_p+h_p\le\binom k2$, since $L[Z_2]$
avoids the matching. If $k<t$, then $k\le2$ and the bound is
strictly negative. If $k\ge t\ge1$, use $g_p\ge1$ and $m_p\ge1$
in the original summand to bound it by
\[
 -(k-t)-(k-t)^2-2t+\binom k2
       \le -2+\frac{(k-t)(3-k+t)}2<0 ,
\]
where $\binom t2-2t\le-2$. For $t=0$ the bound
$-k-k^2+\binom k2$ suffices.

This proves $\sum_p b_p+W_2\le\Delta_0/(1+c)$.
If $\Delta_0=0$ and $\sum_{q\in\cM} b_q+W_2=0$, then
$J_0=\sum_pD_p=0$ by
\eqref{payformula}, and $k=t=0$ for every $p\in\cM$.
In particular, $C_p=C(Z,B)$ and $Z_2=\varnothing$.
Lemma~\ref{refine} now gives $L\subseteq C(Z,B)$.
Thus every edge of $H$ containing exactly one member of $\cM$
lies in $G$, since $L_G(p)=C(Z,B)\cup R$.
Lemma~\ref{collisions} gives the same conclusion for edges
containing two members. This proves $L_H(p)\subseteq L_G(p)$
for every $p\in\cM$.
\end{proof}

\section{Proof of Theorem~\ref{main}}\label{asymptotic}

\begin{proposition}\label{upper}
For every $n\ge n_0$,
\[
 f(n,4)=\ex(n,\K)\le U_0(n).
\]
Equality in the upper bound holds if and only if $n=2m$ for a
Hadamard order $m$.
\end{proposition}

\begin{proof}
Theorem~\ref{kalai} gives $f(n,4)=\ex(n,\K)$. For a maximum
cocycle or a maximum $\K$-free $4$-graph $H$, \eqref{global}
gives $e(H)\le U_0(n)$. Equality in this bound requires $S=0$,
which forces $a=b$ by \eqref{gram} and
makes $M$ a Hadamard matrix. Conversely, if $n=2m$ for a Hadamard
order $m$, a Hadamard matrix of order $m$ gives a Giraud graph with
$U_0(n)$ edges by \eqref{gram}, attaining the bound in both problems.
\end{proof}

\begin{proof}[Proof of Theorem~\ref{main}]
By Lemma~\ref{lower} and Proposition~\ref{upper},
\[
 U_0(n)-o(n^3)=g(n)\le f(n,4)\le\ex(n,\K)\le U_0(n).
\]
Together with \eqref{Uexp} and Theorem~\ref{kalai}, this gives
\eqref{expansion}. For the asymptotic formula for $f(n,4)$ alone,
one can apply \eqref{global} directly to a maximum cocycle, using
only Mackey's results in Lemma~\ref{input}. Dividing by $\binom n4$ and
using \eqref{translation} gives the last assertion.
\end{proof}

\section{Proofs of Theorems~\ref{sharp}--\ref{counter}}\label{secondsection}

\begin{proof}[Proof of Theorem~\ref{sharp}]
By Theorem~\ref{kalai} it suffices to bound $e(G)$ for Giraud graphs.
For $a=a_0$ and $b=b_0$, \eqref{gram} gives
\[
 U_0(n)-e(G)=ab(a-b)/16+S_B/4\ge\Delta_n
\]
with equality precisely for $\mathcal G_n$. For $d>d_0$ we have
$e(G)\le U(a,b)-abd/16\le U_0(n)-(3/8-o(1))\ell^2$. Indeed, if $d\ge4$ this follows from
\eqref{balance} alone. For $d=2,3$ the first loss is at least
$(1/4-o(1))\ell^2$ and the second is at least $(1/8-o(1))\ell^2$.
Since $\Lambda(b_0,a_0)\le b_0^2$, we have
$\Delta_n\le5\ell^2/16$. By Lemma~\ref{duplication}, every member of $\mathcal L_n$
has $B_n$ edges whenever this family is nonempty.
\end{proof}

\begin{proof}[Proof of Theorem~\ref{consecutive}]
Since $m\ge(n-1)/2\ge8$ is a Hadamard order, write $m=4k$.
For $8k-5\le n\le8k+1$, Sidorenko's Hadamard construction~\cite{Si95}
gives an $a_0\times b_0$ matrix with $S_B=\Lambda(b_0,a_0)$ (see
also Marks, Norwood and Poole~\cite{MNP} for the equivalent counts
of odd $2\times2$ submatrices). By \eqref{gram}, the corresponding
Giraud graph has $B_n$ edges. Both assertions now follow from
Theorem~\ref{sharp}.
\end{proof}

\begin{proof}[Proof of Theorem~\ref{counter}]
Put $n=2m+1$. We construct a member $H^*$ of $\mathcal L_n$ which
is not a Giraud graph. Let $M$ be obtained by duplicating a row
of a Hadamard matrix of order $m$. Write $G=G(A,B,M)$, where
$|A|=m+1$ and $|B|=m$, and let $x,y\in A$ index the two copies
of the repeated row. Put $Z=A\setminus\{x,y\}$. Fix $u\in B$
and replace $L_G(xy)=C(Z,B)$ by $C(Z\cup\{u\},B\setminus\{u\})$.
The resulting graph $H^*$ belongs to $\mathcal L_n$, so by
Lemma~\ref{duplication} it is a cocycle with $g(n)$ edges.

Compared with $G$, the graph $H^*$ loses the $m-1$ ordinary edges
$xyzu$ with $z\in Z$ and gains the $m-1$ rectangles $xyuv$ with
$v\in B\setminus\{u\}$. We claim that every $5$-set $X$ meeting
both $A$ and $B$ spans an edge of $H^*$. If
$\min\{|X\cap A|,|X\cap B|\}=1$, then $X$ contains four ordinary
$4$-sets, at most two of which contain $xyu$. If the minimum is
$2$, then $X$ contains two ordinary $4$-sets. At most one can be
a deleted edge, since a deleted edge contains three vertices of
$A$ and its unique vertex in $B$ is $u$. This proves the claim.

Consequently, every independent set of size at least five lies in
$A$ or $B$. In any partition of $[n]$ into two independent sets,
each part therefore has size at most $m+1$ and hence at least $m$.
Since $m\ge8$, the two parts must be $A$ and $B$, up to exchange.
The parts of any Giraud graph are independent, and all ordinary
$4$-sets with respect to its partition are edges. The missing
edges $xyzu$ therefore show that $H^*$ is not a Giraud graph.

For each of the two extremal problems, the maximum is at least
$g(n)$. If it equals $g(n)$, then $H^*$ is the required example.
If it exceeds $g(n)$, then no extremal graph is a Giraud graph.
\end{proof}

\paragraph{Computational verification.}
The computer-assisted inputs are the eight-vertex inequalities
used in Lemma~\ref{input}. The certificates and verification
programs are available in~\cite{MaData,WaData}.

\paragraph{Use of generative AI.}
OpenAI's ChatGPT and Codex assisted substantially in developing
the mathematical arguments, checking calculations, and drafting
and revising the text.

\end{document}